\documentclass[sort&compress,final,12pt]{elsarticle}

\usepackage[T1]{fontenc}
\usepackage[utf8]{inputenc}
\usepackage{amsmath,amssymb,amsthm}
\usepackage{mathrsfs}
\usepackage{geometry}
\usepackage{xcolor}
\usepackage{microtype}
\usepackage{hyperref}

\newtheorem{theorem}{Theorem}[section]
\newtheorem{assumption}{Assumption}
\newtheorem{definition}[theorem]{Definition}
\newtheorem{lemma}[theorem]{Lemma}
\newtheorem{proposition}[theorem]{Proposition}
\newtheorem{remark}[theorem]{Remark}
\numberwithin{equation}{section}

\newcommand{\R}{\mathbb{R}}
\newcommand{\ii}{\mathrm{i}}
\newcommand{\norm}[1]{\lVert#1\rVert}
\newcommand{\ang}[1]{\langle#1\rangle}
\DeclareMathOperator{\Dom}{Dom}

\journal{\empty}
\date{}
\hypersetup{colorlinks=true,linkcolor=blue!45!black,citecolor=blue!45!black,urlcolor=blue!45!black,pdftitle={Long-time stability of nonlinear Klein-Gordon equations on compact manifolds with boundary}}

\begin{document}
\begin{frontmatter}
\title{Long-time stability of nonlinear Klein-Gordon equations on compact manifolds with boundary}

	\author[au1]{Mingjie Sun}
\author[au1]{Xiong Li \footnote{Partially supported by the NSFC (12371158).}}
\author[au2]{Yingdu Dong \footnote{ Corresponding author:~202131130009@mail.bnu.edu.cn}}

\address[au1]{Laboratory of Mathematics and Complex Systems (Ministry of Education), School of Mathematical Sciences, Beijing Normal University, Beijing 100875, People's Republic of China}
\address[au2]{School of Mathematical Sciences, Fudan University, Shanghai, China}

\begin{abstract}
    We prove long-time stability for nonlinear Klein-Gordon equations with homogeneous Dirichlet boundary conditions on smooth compact Riemannian manifolds of dimension two or three. We consider smooth nonlinearities depending on both $x$ and $u$ and vanishing to order at least three at $u=0$. For almost every mass, every integer $h\ge4$ and every $R\ge1$, compatible initial data of size $\varepsilon$ in $H^h\times H^{h-1}$ and bounded in a sufficiently high Sobolev norm give rise to solutions that remain of size $O(\varepsilon)$ in $H^h\times H^{h-1}$ for $|t|\le\varepsilon^{-R}$. To overcome the loss of spectral regularity caused by the boundary, we establish an abstract stability theorem for Hamiltonian systems under a weak nonresonance condition. The proof combines a temporal normal form transformation with the construction of an auxiliary variable of high spectral regularity from time derivatives in a fixed spectral space. Ordinary Sobolev estimates are then recovered by elliptic regularity.
\end{abstract}


\end{frontmatter}

\tableofcontents

\section{Introduction}

Let $\mathcal M$ be a smooth compact Riemannian manifold of dimension $d=2$ or $3$, with nonempty smooth boundary. Consider the nonlinear Klein-Gordon equation
\[
    \begin{cases}
        \partial_t^2u-\Delta u+mu+f(x,u)=0, & x\in\mathcal M,\\
        u=0, & x\in\partial\mathcal M,
    \end{cases}
\]
where $\Delta$ is the Laplace-Beltrami operator, $m>0$ and $f\in C^\infty(\overline{\mathcal M}\times\R;\R)$ satisfies
\[
    f(x,0)=\partial_u f(x,0)=\partial_u^2 f(x,0)=0.
\]

We study the stability of small solutions in ordinary Sobolev spaces over long time intervals. More precisely, given an integer $h\ge4$ and a real number $R\ge1$, the aim is to establish the estimate
\[
    \norm{u(t)}_{H^h}+\norm{\partial_tu(t)}_{H^{h-1}} \lesssim_{h,R}\varepsilon, \qquad |t|\le\varepsilon^{-R},
\]
for initial data satisfying
\[
    \norm{u(0)}_{H^h}+\norm{\partial_tu(0)}_{H^{h-1}} \le\varepsilon,
\]
together with suitable higher regularity and boundary compatibility conditions.

This question is of interest even for equations that are globally well posed in the energy space. For instance, in the case $f(x,u)=u^3$, the conservation of energy yields a uniform bound on the $H_0^1\times L^2$ norm of the solution. Such a bound alone does not preclude the growth of higher Sobolev norms due to the transfer of energy from low to high frequencies.

\paragraph{Previous results}

Birkhoff normal forms are a standard tool for studying the dynamics of small solutions to Hamiltonian partial differential equations over long times. In one space dimension, Bambusi~\cite{Bam03} used this approach to prove stability estimates for small smooth solutions of nonlinear wave equations with Dirichlet boundary conditions. Subsequently, Bambusi and Gr\'ebert~\cite{BG06} established an abstract Birkhoff normal form theorem for Hamiltonian PDEs with tame modulus. Their applications include nonlinear wave equations in one space dimension with Dirichlet or periodic boundary conditions.

In higher dimensions, Delort and Szeftel~\cite{DS04,DS06} studied nonlinear Klein-Gordon equations on compact Riemannian manifolds. They first obtained existence results on tori and spheres and then extended their analysis of the sphere to Zoll manifolds. Their arguments yield bounds on high Sobolev norms over time intervals longer than those provided by the local existence theory. The multilinear estimates for products of eigenfunctions developed in \cite{DS06} also play a fundamental role in the subsequent normal form analysis on compact manifolds. Combining these estimates with the Hamiltonian structure, Bambusi, Delort, Gr\'ebert and Szeftel~\cite{BDGS07} proved almost global existence for semilinear Klein-Gordon equations on Zoll manifolds. More precisely, for almost every mass and any prescribed $R\ge1$, sufficiently small solutions remain of size $O(\varepsilon)$ in a sufficiently high Sobolev norm over time intervals of order $\varepsilon^{-R}$.

A related question concerns the behavior of solutions with low regularity over long times. Bernier and Gr\'ebert~\cite{BG22} developed a Birkhoff normal form theory for Hamiltonian PDEs in their energy space. For the Klein-Gordon equation in one space dimension with homogeneous Dirichlet boundary conditions, they proved that the low harmonic energies are almost conserved. A related result was obtained by Bernier, Gr\'ebert and Rivi\`ere~\cite{BGR23} for nonlinear Klein-Gordon equations on $\mathbb S^2$.

Do the results on almost global existence and stability in high Sobolev norms on Zoll manifolds extend to arbitrary compact Riemannian manifolds without boundary? One of the main difficulties lies in the nonresonance properties of the linear frequencies. Let $\lambda_j^2$ denote the eigenvalues of $-\Delta$ and set $\omega_j=\sqrt{\lambda_j^2+m}$. For $q\ge3$, denote by $\omega_1^*\ge\cdots\ge\omega_q^*$ the nonincreasing rearrangement of $\omega_{j_1},\ldots,\omega_{j_q}$. Following \cite{BBGI}, we distinguish between two types of nonresonance estimates. In terms of the linear frequencies, they take the form
\begin{align}
    \left|\sum_{\ell=1}^q\sigma_\ell\omega_{j_\ell}\right| &\gtrsim_q (1+\omega_3^*)^{-a_q}, \tag{NR3}\\
    \left|\sum_{\ell=1}^q\sigma_\ell\omega_{j_\ell}\right| &\gtrsim_q (1+\omega_1^*)^{-a_q}, \tag{NR1}
\end{align}
where $\sigma_\ell\in\{\pm1\}$ and the exponent $a_q>0$ may differ between the two estimates. These bounds are required only for certain combinations of frequencies. For \textup{(NR1)}, Assumption~\ref{ass:spectral} specifies the combinations used in this paper.

The distinction is particularly important when two frequencies tend to infinity while the others remain bounded. Under \textup{(NR3)}, the small divisor stays uniformly away from zero. Under \textup{(NR1)}, its reciprocal may grow as a power of the largest frequency, leading to a loss of derivatives in the solution of the homological equation. For almost every mass, estimates of type \textup{(NR3)} are available on Zoll manifolds, whereas on general compact manifolds one typically has only the weaker estimate \textup{(NR1)}.

Under weaker nonresonance conditions, early results provided an improvement of the lifespan given by the local existence theory. Delort~\cite{Del09} obtained such an improvement for semilinear Klein-Gordon equations on multidimensional tori. On general compact Riemannian manifolds without boundary, Delort and Imekraz~\cite{DI17} grouped the eigenvalues into suitably separated spectral packets. For a nonlinearity of the form $u^{n+1}$ and almost every mass, they extended the lifespan from order $\varepsilon^{-n}$ to order $\varepsilon^{-An}$ for some $A>1$ and obtained uniform Sobolev estimates on the extended interval. The question remained whether such estimates could be obtained on an arbitrary polynomial time scale.

For nonlinear wave equations on multidimensional tori, Bernier, Faou and Gr\'ebert~\cite{BFG20} obtained stability on arbitrary polynomial time scales with a finite loss of derivatives in the initial data. A key ingredient of their proof is a normal form transformation combined with separate estimates for the low and high frequencies. In particular, the Hamiltonian structure allows them to control the remaining interactions involving two high frequencies.

More recently, Bambusi, Bernier, Gr\'ebert and Imekraz~\cite{BBGI} established an abstract almost global existence theorem for semilinear Hamiltonian PDEs under the weak nonresonance condition \textup{(NR1)} and suitable multilinear estimates. For nonlinear Klein-Gordon equations on arbitrary smooth compact Riemannian manifolds without boundary, they proved almost global existence and stability on arbitrary polynomial time scales.

An important feature of their result is that smallness of the initial data is required only in the Sobolev norm in which stability is established. In a sufficiently high Sobolev norm, the initial data are merely assumed to be bounded. This distinction between the two Sobolev norms also motivates our assumptions on the initial data.

The results of \cite{BBGI} lead to a natural question. Does the stability of small solutions in high Sobolev norms persist on the same time scales on compact Riemannian manifolds with boundary?

In this paper, we address this question for the nonlinear Klein-Gordon equation with homogeneous Dirichlet boundary conditions.

We first establish an abstract stability theorem for Hamiltonian systems of the form
\[
    z_t=Lz+g(z),\qquad L=-\ii\Lambda,
\]
where $\Lambda$ is a positive self-adjoint operator with compact resolvent whose eigenvalues satisfy a weak nonresonance condition of type \textup{(NR1)}. Set $X^s=\Dom(\Lambda^s)$ for $s\ge0$. We assume that the nonlinear Hamiltonian vector field $g$ is smooth on two fixed spectral spaces $X^b$ and $X^{s_c}$ and vanishes to order at least three at the origin.

For any integer $J\ge0$ and any $R\ge1$, we obtain
\[
    \max_{0\le j\le J}\norm{\partial_t^jz(t)}_{X^{s_c}}\lesssim_{J,R}\varepsilon,\qquad |t|\le\varepsilon^{-R},
\]
provided that the initial data are compatible, the initial time derivatives through order $J$ are of size $\varepsilon$ in $X^{s_c}$ and those through order $J+2K$ are bounded in the same space for some $K=K(J,R)$. In particular, the regularity assumptions on $g$ are independent of $J$. See Theorem~\ref{thm:abstract} for the full statement.

As an application, we prove the stability estimate stated at the beginning of this section for the Dirichlet Klein-Gordon equation in dimensions two and three. There exists a set of masses of full measure, depending only on the manifold, for which the estimate holds for every integer $h\ge4$ and every $R\ge1$. In addition to smallness in $H^h\times H^{h-1}$, the initial data are required to be bounded in $H^{h+2K}\times H^{h+2K-1}$, with $K=K(h,R)$, and to satisfy the corresponding nonlinear boundary compatibility conditions. See Theorem~\ref{thm:main} for the full statement.

\paragraph{The effect of the boundary}

For the Dirichlet problem, the weak nonresonance condition \textup{(NR1)} can still be verified for almost every mass by adapting the argument of Delort and Imekraz~\cite{DI17} (see Proposition~\ref{prop:mass}). The presence of the boundary, however, makes it harder to control high Sobolev norms.

Let $\Delta_D$ denote the Dirichlet Laplacian and set
\[
    H_D^s=\Dom((1-\Delta_D)^{s/2}).
\]
In contrast to the boundaryless case, the spectral spaces $H_D^s$ impose additional boundary conditions as $s$ increases. In particular, for integer $s$, membership in $H_D^s$ requires
\[
    \gamma\Delta^ju=0, \qquad 2j+\tfrac12<s,
\]
where $\gamma$ denotes the boundary trace operator (see \cite{Grubb}).

The difficulty already arises for the cubic nonlinearity on the Euclidean unit disk or ball. Let $\nu$ be the outer unit normal and $\kappa=d-1$ the sum of the principal curvatures of the boundary. For a smooth function $u$ satisfying $\gamma u=\gamma\Delta u=0$, one has $\gamma(u^3)=\gamma\Delta(u^3)=0$, whereas
\begin{equation}\label{eq:curvature}
    \gamma\Delta^2(u^3) =24(\partial_\nu u)^2\partial_\nu^2u =-24\kappa(\partial_\nu u)^3.
\end{equation}
Indeed, on the boundary, $\nabla u=(\partial_\nu u)\nu$ and $\partial_\nu^2u=-\kappa\partial_\nu u$. Consequently, for a positive first Dirichlet eigenfunction $e_1$,
\[
    e_1\in\bigcap_{s\ge0}H_D^s,\qquad e_1^3\notin H_D^5.
\]
In the Hamiltonian formulation (see \eqref{eq:canonical}), $g(\delta e_1)$ is a nonzero multiple of $(-\Delta_D+m)^{-1/4}e_1^3$ for every real $\delta\ne0$. Since this operator gains half a derivative on the spectral scale, $g(\delta e_1)\notin H_D^{11/2}$. Thus the nonlinear vector field fails to satisfy the regularity assumptions of \cite{BBGI} on the full spectral scale, even for arbitrarily small data.

Moreover, the obstruction concerns the solution itself. For a sufficiently smooth solution of the cubic Klein-Gordon equation, the Dirichlet condition and the equation imply
\begin{equation}\label{eq:nonlinear-traces}
    \begin{aligned}
        \gamma\Delta u&=\gamma\Delta^2u=0,\\
        \gamma\Delta^3u &=\gamma\Delta^2(u^3) =-24\kappa(\partial_\nu u)^3.
    \end{aligned}
\end{equation}
Thus even a smooth solution need not belong to $H_D^7$.

These identities also illustrate the nonlinear nature of the boundary compatibility conditions. In particular, multiplication of compatible initial data by a small constant need not preserve compatibility (see Remark~\ref{rem:jets-nonconic-data}).

The problem is therefore to obtain stability in arbitrarily high ordinary Sobolev norms without assuming that either the nonlinearity or the solution has the corresponding high spectral regularity.

\paragraph{Main ideas of the proof}

The main idea is to measure higher regularity by successive time derivatives in a fixed spectral space and to perform the high Sobolev estimates on a suitably constructed auxiliary variable.

We first construct a finite normal form by exploiting the temporal oscillations of the Hamiltonian monomials. Averaging along the linear flow allows us to solve the homological equations on the two fixed spaces $X^b$ and $X^{s_c}$. For any prescribed integer $M\ge4$, the resulting symplectic transformation $z=\Phi_M(w)$ gives
\[
    w_t=Lw+Q(w)+R_M(w),
\]
where $Q$ is a polynomial vector field and $R_M$ vanishes to order $M$ at the origin.

The key observation is that, for each homogeneous Hamiltonian retained in the normal form, the restriction on its temporal frequencies, together with the boundedness of its vector field on $X^b$, yields the multilinear estimates of \cite{BBGI} with an exponent independent of both the degree of the Hamiltonian and the order of localization. Consequently, $Q$ acts on all the higher spectral spaces needed in the proof.

The main difficulty lies in the treatment of the remainder. Increasing $M$ improves the order of smallness of $R_M(w)$ in $X^{s_c}$, but $R_M(w)$ need not belong to $X^{s_c+J}$. Consequently, the transformed equation does not directly provide an energy estimate in this higher space.

To overcome this difficulty, we construct an auxiliary variable from the time derivatives of $w$ in $X^{s_c}$.

The case $J=1$ illustrates the construction. Set $W_1=\partial_tw$ and define $v$ by
\[
    Lv+Q(v)=W_1.
\]
Since $L^{-1}$ maps $X^{s_c}$ continuously into $X^{s_c+1}$ and $DQ(0)=0$, this equation determines a unique small $v\in X^{s_c+1}$ for small $W_1\in X^{s_c}$. Moreover,
\[
    L(w-v)=Q(v)-Q(w)-R_M(w),
\]
which gives $\norm{w-v}_{X^{s_c}}\lesssim\varepsilon^M$ as long as $w$ and $W_1$ are of size $O(\varepsilon)$ in $X^{s_c}$.

Set $E=\partial_tv-W_1$. Differentiating the equation for $v$ and using the equation for $w$ yields
\begin{equation}\label{eq:first-dynamic-upgrade}
    (L+DQ(v))E =\bigl(DQ(w)-DQ(v)\bigr)W_1 +\partial_tR_M(w).
\end{equation}
The cancellation of $\partial_t^2w$ in \eqref{eq:first-dynamic-upgrade} is crucial. We need this derivative to justify the calculation, but its size does not enter the estimate. The expression on the right is $O(\varepsilon^M)$ in $X^{s_c}$. Inverting $L+DQ(v)$ yields
\[
    \partial_tv=Lv+Q(v)+E, \qquad \norm{E}_{X^{s_c+1}}\lesssim\varepsilon^M.
\]

For general $J$, we construct $v$ by solving a finite system of equations for $V_0,\ldots,V_J$, with
\[
    V_0=v,\qquad V_J=\partial_t^Jw,\qquad V_j\in X^{s_c+J-j}.
\]
A similar cancellation of $\partial_t^{J+1}w$, followed by a successive recovery of spectral regularity, gives
\[
    \partial_tv=Lv+Q(v)+E_0(t), \qquad \norm{E_0(t)}_{X^{s_c+J}} \lesssim\varepsilon^M,
\]
as long as the time derivatives of $w$ through order $J$ remain of size $O(\varepsilon)$ in $X^{s_c}$. In particular, the forcing term $E_0$ has the required high spectral regularity even though the estimates for $R_M$ are used only in the fixed space $X^{s_c}$.

A second preparation is needed at the initial time. We assume only that the higher initial time derivatives are bounded, whereas the subsequent normal form argument requires the contribution of high frequencies to the prepared initial datum to be small. Interpolation between the initial time derivatives through orders $J$ and $J+2K$ gives a bound of order $\sqrt{\varepsilon}$ through order $J+K$. Comparing the preparations of lengths $J$ and $J+K$ yields a decomposition $v(0)=b_0+e_0$ with
\[
    \norm{b_0}_{X^{s_c+J+K}} \lesssim\sqrt{\varepsilon}, \qquad \norm{e_0}_{X^{s_c+J}} \lesssim\varepsilon^{M/2}.
\]
This decomposition gives the required smallness of $v(0)$ at high frequencies.

The finite normal form theorem and the resonant energy estimates of \cite[Theorem~6.4 and Proposition~6.8]{BBGI} are then applied to the polynomial part of the prepared equation, taking into account the continuous forcing $E_0$. The resulting bound on $v$ in $X^{s_c+J}$ allows us to recover the estimates for the actual time derivatives of $w$ and hence of $z$ in $X^{s_c}$.

Finally, for the Dirichlet Klein-Gordon equation, we take
\[
    b=\frac32,\qquad s_c=\frac72,\qquad J=h-4.
\]
Applying ordinary Dirichlet elliptic regularity successively to
\[
    (-\Delta+m)\partial_t^ju =-\partial_t^{j+2}u-\partial_t^jf(x,u)
\]
recovers the desired spatial regularity and the corresponding Sobolev estimates. In particular, increasing the target Sobolev order requires only the control of additional time derivatives in the same spectral space.

The paper is organized as follows. Section~\ref{sec:abstract} introduces the abstract setting and states the stability theorem. The finite temporal normal form is constructed in Section~\ref{sec:temporal}. Sections~\ref{sec:time-jet-preparation} and~\ref{sec:dyn-preparation} are devoted to the preparation of time derivatives at the initial time and along a solution, respectively. Section~\ref{sec:forced-prepared-stability} establishes the stability estimate for the prepared equation with continuous forcing. The proof of Theorem~\ref{thm:abstract} is completed in Section~\ref{sec:main-proof}. The last two sections are devoted to the Dirichlet Klein-Gordon equation and the proof of Theorem~\ref{thm:main}.

\section{Abstract theorem}\label{sec:abstract}

\subsection{Spectral scale and two fixed nonlinear spaces}

Let $\mathcal H$ be a complex Hilbert space with a chosen real orthonormal basis $(e_j)_{j\ge1}$, which defines complex conjugation. On $\mathcal H$, consider a positive self-adjoint operator $\Lambda$ with compact resolvent, diagonal in the chosen basis, such that
\[
    \Lambda e_j=\omega_j e_j,\qquad \inf_j\omega_j>0.
\]
For $s\ge0$, set
\[
    X^s=\Dom(\Lambda^s),\qquad \norm{z}_{X^s}^2=\sum_j\omega_j^{2s}|z_j|^2.
\]
For $s<0$, let $X^s$ be the completion of $\mathcal H$ with respect to the same norm, so that $\mathcal H$ is continuously embedded in $X^s$. Set $L=-\ii\Lambda$. By the spectral representation, $e^{tL}$ is a strongly continuous isometric group on every $X^s$, and $L^{-1}:X^s\to X^{s+1}$ is bounded.

Consider the Hamiltonian system
\begin{equation}\label{eq:abstract-evolution}
    z_t=Lz+g(z),\qquad H=H_0+G,
\end{equation}
with the symplectic form
\[
    \Omega=\ii\sum_j dz_j\wedge d\bar z_j.
\]
Its restriction to $X^s$ is continuous and weakly nondegenerate for every $s\ge0$. For $z\in X^{1/2}$,
\[
    H_0(z)=\sum_j\omega_j|z_j|^2
\]
is the linear Hamiltonian, and $G$ is a real nonlinear Hamiltonian defined near the origin, with $g=X_G$. The Hamiltonian vector field and the Poisson bracket are defined by
\[
    X_P=-\ii\partial_{\bar z}P,\qquad \{P,F\}=dP[X_F].
\]
Throughout the paper, all differentials on complex spaces are understood in the real Fr\'echet sense.

The following assumptions concern the spectral properties of the linear operator and the regularity of the nonlinear Hamiltonian and its vector field, respectively.

\begin{assumption}[Weyl law, clustering, and nonresonance]\label{ass:spectral}
    There exists $\beta>0$ such that
    \begin{equation}\label{eq:abstract-packets}
        \#\{j\in\mathbb N:\omega_j\le T\} \asymp T^\beta,\qquad T\to\infty.
    \end{equation}
    Moreover, there exist $\Upsilon>0$ and a family of pairwise disjoint finite sets $\mathcal C_k\subset\mathbb N$, $k\ge1$, such that
    \[
        \bigcup_{k\ge1}\mathcal C_k=\mathbb N,\qquad C_\Lambda:= \sup_{\substack{k\ge1\\ j\in\mathcal C_k}} |\omega_j-\Upsilon k|<\infty.
    \]
    Empty packets are allowed.

    We impose the following nonresonance condition on the frequencies. For every $q\ge1$, there exist $c_q,a_q>0$ such that
    \begin{equation}\label{eq:nr}
        \left|\sum_{\ell=1}^q\sigma_\ell\omega_{j_\ell}\right| \ge c_q\left(1+\max_{1\le\ell\le q}\omega_{j_\ell}\right)^{-a_q}
    \end{equation}
    for all $(j_1,\ldots,j_q)\in\mathbb N^q$ and $\sigma_\ell\in\{\pm1\}$ whenever
    \[
        \sum_{\ell:\,j_\ell\in\mathcal C_k}\sigma_\ell\ne0 \qquad\text{for some }k\ge1.
    \]
\end{assumption}

Without loss of generality, the exponents $a_q$ are assumed to be nondecreasing in $q$, and the eigenvalues $\omega_j$ are also assumed to be arranged in nondecreasing order, with the eigenvectors and packet memberships reindexed accordingly.

The clusters induce an orthogonal decomposition of $\mathcal H$ into subspaces of finite dimension spanned by eigenvectors of $\Lambda$. We define the associated projections as follows.

\begin{definition}[Packet projections]
    For each $k\ge1$, set
    \[
        E_k=\operatorname{span}_{\mathbb C} \{e_j:j\in\mathcal C_k\}.
    \]
    Let $\Pi_k$ be the orthogonal projection onto $E_k$, given by
    \[
        \Pi_k z=\sum_{j\in\mathcal C_k}z_j e_j.
    \]
    For $N\ge1$, define
    \[
        \Pi_{\le N}:=\sum_{k=1}^N\Pi_k,\qquad \Pi_{>N}:=I-\Pi_{\le N}.
    \]
\end{definition}

\begin{definition}[Packet norms]
    For $s\in\mathbb R$, the packet norm of order $s$ on $X^s$ is defined by
    \[
        \left(\sum_{k\ge1}k^{2s}\|\Pi_k z\|_{\mathcal H}^2\right)^{1/2}.
    \]
\end{definition}

The clustering bound and the uniform positivity of the frequencies imply
\[
    \omega_j\asymp k,\qquad j\in\mathcal C_k.
\]
Consequently, for every $s\in\mathbb R$,
\[
    \|z\|_{X^s}^2\asymp_s \sum_{k\ge1}k^{2s}\|\Pi_k z\|_{\mathcal H}^2.
\]

\begin{remark}[Comparison with BBGI]
    In the notation of \cite[Section~2]{BBGI}, the clustering condition considered here corresponds to the special case $\alpha=1$. Only this case is treated in the present paper.

    The exponents $a_q$ in \eqref{eq:nr} are frequency exponents. By the Weyl law and the nondecreasing ordering of the eigenvalues,
    \[
        1+\omega_j\asymp j^{1/\beta}.
    \]
    Thus the mode index exponents in the nonresonance condition of \cite{BBGI} can be converted into frequency exponents using the Weyl exponent $\beta$.
\end{remark}

\begin{assumption}[Hamiltonian nonlinearity]\label{ass:nonlinear}
    Fix $b\ge1/2$, set $\nu=\max(b,1)$, and fix $s_c\ge\nu+2$. Let $U_b$ be an open neighborhood of zero in $X^b$ and set $U_c=U_b\cap X^{s_c}$.

    There exists a Hamiltonian $G\in C^\infty(U_b;\mathbb R)$ whose Hamiltonian vector field $g_b:=X_G$ satisfies
    \[
        g_b\in C^\infty(U_b;X^b),\qquad g_b(U_c)\subset X^{s_c},\qquad g_c:=g_b|_{U_c}\in C^\infty(U_c;X^{s_c}),
    \]
    and
    \[
        g_b(0)=Dg_b(0)=D^2g_b(0)=0.
    \]
\end{assumption}

\begin{remark}[Nonlinear estimates]
    Let $\iota:X^{s_c}\hookrightarrow X^b$ be the natural embedding. By consistency of the two restrictions,
    \[
        \iota\circ g_c=g_b\circ\iota.
    \]
    Consequently,
    \[
        D^mg_c(0)=0,\qquad m=0,1,2,
    \]
    so that $g_c$ also vanishes to order at least three at zero.

    For $s\in\{b,s_c\}$, let $g^{[s]}$ denote the restriction of $g$ to $U_b\cap X^s$. By smoothness, for every integer $M\ge1$ there exists $\rho_{s,M}>0$ such that
    \[
        \sup_{\|z\|_{X^s}\le\rho_{s,M}}\left(\|g^{[s]}(z)\|_{X^s}+\sum_{m=1}^M\|D^mg^{[s]}(z)\|_{\mathcal L^m(X^s;X^s)}\right)<\infty.
    \]
\end{remark}

The additive constant in $G$ is fixed by the normalization $G(0)=0$. The condition $b\ge1/2$ makes $H_0$ a continuous quadratic form on both fixed spaces. No mapping property $g:X^{s_c+k}\to X^{s_c+k}$ is required for any $k>0$.

\paragraph{Time derivatives}
All time intervals have nonempty interior. For a time interval $I$, membership in $C^k(I;X)$ requires the interior derivatives through order $k$ to extend continuously to any endpoints included in $I$. At such endpoints, derivatives are taken from within $I$.

\subsection{Compatible nonlinear time jets}

Given an initial datum $z_0\in U_c$, denote by $z_0^{(j)}$ the initial jet of order $j$, defined recursively from \eqref{eq:abstract-evolution}. Whenever the expressions on the right are well defined in $X^{s_c}$, the first few jets are given by
\[
    \begin{aligned}
        z_0^{(0)}&=z_0,\\
        z_0^{(1)}&=Lz_0+g(z_0),\\
        z_0^{(2)}&=Lz_0^{(1)}+Dg(z_0)[z_0^{(1)}],\\
        z_0^{(3)}&=Lz_0^{(2)}+Dg(z_0)[z_0^{(2)}] +D^2g(z_0)[z_0^{(1)},z_0^{(1)}].
    \end{aligned}
\]
More generally, the nonlinear expressions appearing in the recursion are defined by
\begin{equation}\label{eq:abstract-jet-expression}
    g_j(z_0^{(0)},\ldots,z_0^{(j)}) := \left. \partial_t^j g\left(\sum_{a=0}^j\frac{t^a}{a!}z_0^{(a)}\right) \right|_{t=0},
\end{equation}
for $z_0^{(0)}\in U_c$ and $z_0^{(1)},\ldots,z_0^{(j)}\in X^{s_c}$.

The notation $\Dom(T;Y)$ denotes the domain of $T$ when it is viewed as an operator on $Y$. Since $\Dom(L;X^{s_c})=X^{s_c+1}$, for an integer $N\ge1$, denote by $\mathcal D_g^N(X^{s_c})$ the set of initial data $z_0\in U_c$ for which the recursively determined jets $z_0^{(0)},\ldots,z_0^{(N)}$ satisfy
\begin{equation}\label{eq:nonlinear-jet-domain}
    \begin{alignedat}{2}
        &z_0^{(0)}=z_0,\qquad &&z_0^{(j+1)}=Lz_0^{(j)}+g_j(z_0^{(0)},\ldots,z_0^{(j)}),\\
        &z_0^{(N)}\in X^{s_c}, &&z_0^{(j)}\in X^{s_c+1}.
    \end{alignedat}
    \qquad 0\le j<N.
\end{equation}
Define the initial jet size by
\[
    \mathfrak J_N(z_0) :=\max_{0\le j\le N}\norm{z_0^{(j)}}_{X^{s_c}}.
\]
For $N=0$, set
\[
    \mathcal D_g^0(X^{s_c})=U_c,\qquad \mathfrak J_0(z_0)=\norm{z_0}_{X^{s_c}}.
\]

Note that the initial jets $z_0^{(j)}$ are defined without assuming the existence or time differentiability of a solution. Lemma~\ref{lem:jet-domain} establishes that, for $z_0\in\mathcal D_g^N(X^{s_c})$, the corresponding solution satisfies
\[
    z_0^{(j)}=\partial_t^jz(0),\qquad 0\le j\le N.
\]
In general, for $N\ge2$, the nonlinear domain $\mathcal D_g^N(X^{s_c})$ need not coincide with $U_c\cap X^{s_c+N}$. Lemma~\ref{lem:nontrivial-jet-data} below shows that $\mathcal D_g^N(X^{s_c})$ contains nonzero initial data with arbitrarily small $\mathfrak J_N(z_0)$.

\begin{theorem}\label{thm:abstract}
    Under Assumptions~\ref{ass:spectral} and \ref{ass:nonlinear}, for any integer $J\ge0$ and any $R\ge1$, there exists an integer $K=K(J,R)\ge1$ such that for every $B>0$, there exists $\varepsilon_0=\varepsilon_0(J,R,B)>0$ with the following property.

    If the initial datum $z_0$ satisfies
    \begin{equation}\label{eq:abstract-data}
        \begin{aligned}
            &z_0\in\mathcal D_g^{J+2K}(X^{s_c}),\\
            &\mathfrak J_{J+2K}(z_0)\le B,\\
            &\mathfrak J_J(z_0)\le\varepsilon<\varepsilon_0,
        \end{aligned}
    \end{equation}
    with $\varepsilon>0$, then there exists a unique solution
    \[
        z\in C^{J+2K} ([-\varepsilon^{-R},\varepsilon^{-R}];X^{s_c})
    \]
    to \eqref{eq:abstract-evolution} with initial datum $z(0)=z_0$, satisfying
    \begin{equation}\label{eq:abstract-stability}
        \max_{0\le j\le J} \norm{\partial_t^jz(t)}_{X^{s_c}} \lesssim_{J,R}\varepsilon, \qquad |t|\le\varepsilon^{-R}.
    \end{equation}
    Moreover, if $z_0\in\mathcal D_g^N(X^{s_c})$ for some integer $N>J+2K$, then
    \[
        z\in C^N ([-\varepsilon^{-R},\varepsilon^{-R}];X^{s_c}).
    \]
\end{theorem}

In the above theorem, the dependence on the fixed spectral and nonlinear data, including $b$ and $s_c$, is omitted from the notation.

\begin{remark}
    For $J=0$, Theorem~\ref{thm:abstract} gives polynomial time stability in the fixed space $X^{s_c}$. For $J>0$, the stability estimate extends to all time derivatives through order $J$, measured in the same space $X^{s_c}$, without requiring additional mapping properties of $g$ on higher spectral spaces.

    The derivatives of orders $J+1,\ldots,J+2K$ remain continuous on the same time interval, but no bound uniform in $\varepsilon$ is asserted for these derivatives.
\end{remark}

\section{A finite temporal normal form}\label{sec:temporal}

Consider the Hamiltonian system \eqref{eq:abstract-evolution} under Assumptions~\ref{ass:spectral} and~\ref{ass:nonlinear}. Although $g$ is assumed to be smooth only on $X^b$ and $X^{s_c}$, the proof of Theorem~\ref{thm:abstract} requires estimates on higher spectral spaces. The purpose of the symplectic change of variables constructed below is to obtain these estimates for the polynomial part of the transformed nonlinearity up to any prescribed finite degree.

\subsection{Homogeneous Hamiltonians on the two fixed spaces}

By Assumption~\ref{ass:nonlinear}, for $s\in\{b,s_c\}$, the homogeneous term of degree $r\ge3$ in the Taylor expansion of $g$ at zero is
\[
    \frac{1}{r!}D^rg(0)[z,\ldots,z],\qquad z\in X^s.
\]
Its polarization $D^rg(0)/r!$ is the unique symmetric real $r$-linear map whose restriction to the diagonal is the given polynomial. It is bounded from $(X^s)^r$ to $X^s$. Taylor's formula gives the corresponding remainder estimates to any finite order on both spaces.

Consider real homogeneous Hamiltonians whose vector fields are bounded polynomials on $X^b$ and $X^{s_c}$, with consistent restrictions to $X^{s_c}\subset X^b$. These mapping properties are preserved under finite sums and Poisson brackets. Indeed, by the continuity of the pairing in $\mathcal H$ and the symmetry of the second differentials, differentiating $\{P,F\}=dP[X_F]$ gives
\[
    X_{\{P,F\}}=DX_P\,X_F-DX_F\,X_P.
\]
Both terms on the right are bounded polynomials on each of the two spaces, so taking a Poisson bracket causes no loss of regularity. Averages along the linear flow with real $L^1$ kernels also preserve these mapping properties, as shown in the proof of Lemma~\ref{lem:temporal-inverse}.

\subsection{The homological equation}

For a monomial $m(z)=z^\alpha\bar z^\beta$, set $\Theta=\Theta_{\alpha\beta}=\sum_j(\alpha_j-\beta_j)\omega_j$. Along the linear flow $S_t=e^{\ii t\Lambda}=e^{-tL}$,
\[
    m(S_tz)=e^{\ii t\Theta}m(z).
\]
Thus $m$ may oscillate slowly even when the individual frequencies $\omega_j$ are large.

At each step of the normal form construction, the aim is to retain the slowly oscillating terms and eliminate the rapidly oscillating ones. Let $P$ be the term of degree $q\ge4$ in the current Hamiltonian. By the Lie expansion in the proof of Proposition~\ref{prop:temporal-nf}, composition with the flow of a Hamiltonian $F$ of degree $q$ at time one changes this term to $P+\{H_0,F\}$. Thus the problem is to find $F$ such that
\begin{equation}\label{eq:temporal-homological-target}
    P+\{H_0,F\}=Q,
\end{equation}
where $Q$ is the part of $P$ to be retained.

On finite linear combinations of the basis vectors,
\[
    \{H_0,m\}(z) =\left.\frac{d}{dt}m(S_tz)\right|_{t=0} =\ii\Theta m(z).
\]
If $c$ and $d$ are the coefficients of $m$ in $P$ and $F$, respectively, its coefficient in $Q$ is $c+\ii\Theta d$. For $\Theta\ne0$, eliminating $cm$ would require $d=-c/(\ii\Theta)$, which can be large when $|\Theta|$ is small.

To avoid small divisors, fix a real even function $\chi\in C_c^\infty(\R)$ equal to one on $[-1,1]$ and zero outside $(-2,2)$, and require
\[
    c+\ii\Theta d=c\chi(\Theta).
\]
This retains $cm$ for $|\Theta|\le1$ and eliminates it for $|\Theta|\ge2$. Solving for $d$ when $\Theta\ne0$ and choosing $d=0$ when $\Theta=0$ gives $d=ch(\Theta)$, where
\[
    h(\xi)=\frac{\ii(1-\chi(\xi))}{\xi}\quad(\xi\ne0), \qquad h(0)=0.
\]

To realize these multipliers on both fixed spaces, observe that for any real $\kappa\in L^1(\R)$,
\[
    \int_\R\kappa(t)m(S_tz)\,dt =\widehat\kappa(\Theta)m(z),\qquad \widehat\kappa(\xi)=\int_\R\kappa(t)e^{\ii t\xi}\,dt.
\]
This suggests constructing $Q$ and $F$ by averaging $P(S_tz)$ against the inverse Fourier transforms of $\chi$ and $h$, respectively.

\begin{lemma}\label{lem:temporal-inverse}
    Let $P$ be a real homogeneous Hamiltonian of degree $q$ whose vector field is a bounded polynomial on both $X^b$ and $X^{s_c}$, with consistent restrictions.

    Set
    \[
        h(\xi)=\frac{\ii(1-\chi(\xi))}{\xi}\quad(\xi\ne0), \qquad h(0)=0.
    \]
    There exist real homogeneous Hamiltonians $\mathcal T P$ and $\mathcal I P$ of degree $q$ with the following property. On any subspace spanned by finitely many of the basis vectors $e_j$, write
    \[
        P(z)=\sum_{|\alpha|+|\beta|=q} c_{\alpha\beta}z^\alpha\bar z^\beta.
    \]
    Then, on the same subspace,
    \begin{equation}\label{eq:temporal-multipliers}
        \begin{aligned}
            (\mathcal T P)(z) &=\sum_{|\alpha|+|\beta|=q} \chi(\Theta_{\alpha\beta})c_{\alpha\beta} z^\alpha\bar z^\beta,\\
            (\mathcal I P)(z) &=\sum_{|\alpha|+|\beta|=q} h(\Theta_{\alpha\beta})c_{\alpha\beta} z^\alpha\bar z^\beta.
        \end{aligned}
    \end{equation}
    Both vector fields satisfy the same bounds as $X_P$ on $X^b$ and $X^{s_c}$, up to constants depending only on $q$ and $\chi$. These bounds are uniform over all finite sets of basis vectors. Moreover, $\mathcal T P$ contains only monomials with $|\Theta|\le2$, and $\mathcal I P$ solves
    \begin{equation}\label{eq:temporal-homological}
        \{H_0,\mathcal I P\}=-(P-\mathcal T P).
    \end{equation}
\end{lemma}
\begin{proof}
    Set $k_0=\check\chi$ and $k=\check h$, where $\check a$ denotes the inverse Fourier transform of $a$, taken in $L^2(\R)$ for $a=h$. Since $\chi\in C_c^\infty(\R)$, $k_0$ is a Schwartz function. Moreover, $h,h'\in L^2(\R)$, so that Plancherel's identity and the Cauchy-Schwarz inequality give
    \[
        \norm{k}_{L^1} \le \left(\int_{\R}(1+t^2)^{-1}\,dt\right)^{1/2} \norm{(1+t^2)^{1/2}k}_{L^2}<\infty.
    \]
    By Fourier inversion and continuity, for every $\xi\in\R$,
    \[
        \widehat{k_0}(\xi)=\chi(\xi),\qquad \widehat k(\xi)=h(\xi),
    \]
    in particular at every temporal frequency $\xi=\Theta_{\alpha\beta}$. Both kernels are real since $\chi(-\xi)=\overline{\chi(\xi)}$ and $h(-\xi)=\overline{h(\xi)}$.

    For each $z$, define
    \begin{equation}\label{eq:temporal-integrals}
        \mathcal T P(z)=\int_{\R}k_0(t)P(S_tz)\,dt, \qquad \mathcal I P(z)=\int_{\R}k(t)P(S_tz)\,dt.
    \end{equation}
    Both Hamiltonians are real and homogeneous of degree $q$. Since $S_t$ is symplectic,
    \[
        X_{P\circ S_t}(z)=S_{-t}X_P(S_tz).
    \]
    Differentiating the integrals in \eqref{eq:temporal-integrals} and using the weak nondegeneracy of $\Omega$ gives
    \begin{equation}\label{eq:temporal-vector-fields}
        \begin{aligned}
            X_{\mathcal T P}(z) &=\int_\R k_0(t)S_{-t}X_P(S_tz)\,dt,\\
            X_{\mathcal I P}(z) &=\int_\R k(t)S_{-t}X_P(S_tz)\,dt.
        \end{aligned}
    \end{equation}

    Fix $s\in\{b,s_c\}$ and let $A$ be the polarization of $X_P$ on $X^s$. For fixed $u_1,\ldots,u_{q-1}\in X^s$, the map
    \[
        t\longmapsto S_{-t}A(S_tu_1,\ldots,S_tu_{q-1})
    \]
    is continuous in $X^s$ by the strong continuity of $S_t$. By the isometry of $S_t$,
    \[
        \|S_{-t}A(S_tu_1,\ldots,S_tu_{q-1})\|_{X^s} \le \|A\|_{\mathcal L^{q-1}(X^s;X^s)} \prod_{j=1}^{q-1}\|u_j\|_{X^s}.
    \]
    Since $k_0,k\in L^1(\R)$, for $\kappa\in\{k_0,k\}$, the Bochner integral
    \[
        A_\kappa(u_1,\ldots,u_{q-1}) =\int_\R \kappa(t)S_{-t}A(S_tu_1,\ldots,S_tu_{q-1})\,dt
    \]
    converges in $X^s$ and defines a symmetric multilinear map satisfying
    \[
        \|A_\kappa\|_{\mathcal L^{q-1}(X^s;X^s)} \le \|\kappa\|_{L^1(\R)} \|A\|_{\mathcal L^{q-1}(X^s;X^s)}.
    \]
    The uniform bound in $t$ also justifies differentiation under the integral sign. Taking $u_1=\cdots=u_{q-1}=z$ gives
    \[
        A_{k_0}(z,\ldots,z)=X_{\mathcal T P}(z),\qquad A_k(z,\ldots,z)=X_{\mathcal I P}(z).
    \]
    The derivative estimates follow by multilinearity.

    For $z$ in the span of finitely many basis vectors, substituting
    \[
        P(S_tz)=\sum_{|\alpha|+|\beta|=q} c_{\alpha\beta}e^{\ii t\Theta_{\alpha\beta}} z^\alpha\bar z^\beta
    \]
    into \eqref{eq:temporal-integrals} gives \eqref{eq:temporal-multipliers} since $\widehat{k_0}=\chi$ and $\widehat k=h$.

    The support property follows from the choice of $\chi$. The coefficient calculation preceding the lemma verifies \eqref{eq:temporal-homological-target} with $F=\mathcal I P$ and $Q=\mathcal T P$, and hence gives \eqref{eq:temporal-homological}. Since $H_0$ is a continuous quadratic form and $X_{\mathcal I P}$ is continuous on both spaces, the homological equation extends by density to both spaces.

\end{proof}

\subsection{The domain of the generator and the Hamiltonian flow}

To use the flow of $\mathcal I P$ as a change of variables in \eqref{eq:abstract-evolution}, it remains to check that the flow preserves the domain of $L$. For $s\in\{b,s_c\}$, this domain is $\Dom(L;X^s)=\{z\in X^s:Lz\in X^s\}$, equipped with the graph norm.

\begin{lemma}\label{lem:temporal-domain}
    With the notation of Lemma~\ref{lem:temporal-inverse}, set $F=\mathcal I P$ and $V=P-\mathcal T P$. For $s\in\{b,s_c\}$, the local Hamiltonian flow $\Phi_F^\tau$ is symplectic on $X^s$ and preserves $\Dom(L;X^s)$ as long as the trajectory remains in a sufficiently small ball in $X^s$. For every $z\in\Dom(L;X^s)$,
    \begin{equation}\label{eq:temporal-commutator}
        DX_F(z)[Lz]-LX_F(z)=X_V(z).
    \end{equation}
    For fixed $\tau$, the change of variables $z=\Phi_F^\tau(w)$ conjugates the Hamiltonian equations for $H$ and $H\circ\Phi_F^\tau$ wherever the change of variables is defined. The conjugacy holds for strong solutions in $\Dom(L;X^s)$ and, by approximation, for mild solutions in $X^s$.
\end{lemma}
\begin{proof}
    Fix $s\in\{b,s_c\}$. Since $X_F$ is a bounded polynomial on $X^s$, it generates a local $C^\infty$ flow. For $y(\tau)=\Phi_F^\tau(z)$, set
    \[
        U(\tau)=D_z\Phi_F^\tau(z)[u],\qquad W(\tau)=D_z\Phi_F^\tau(z)[w].
    \]
    The variational equation gives
    \[
        \dot U=DX_F(y(\tau))[U],\qquad \dot W=DX_F(y(\tau))[W].
    \]
    Hence,
    \[
        \begin{aligned}
            \frac{d}{d\tau}\Omega(U,W) &=\Omega(\dot U,W)+\Omega(U,\dot W)\\
            &=d^2F(y(\tau))[U,W] -d^2F(y(\tau))[W,U]\\
            &=0.
        \end{aligned}
    \]
    Since $\Phi_F^0=\operatorname{Id}$, this gives
    \[
        \Omega(D_z\Phi_F^\tau(z)[u], D_z\Phi_F^\tau(z)[w]) =\Omega(u,w).
    \]
    Thus $\Phi_F^\tau$ is symplectic.

    To prove \eqref{eq:temporal-commutator}, it is first necessary to show that $X_F(z)\in\Dom(L;X^s)$ for $z\in\Dom(L;X^s)$. Since $-\ii\xi h(\xi)=1-\chi(\xi)$, Fourier inversion gives
    \begin{equation}\label{eq:kernel-measure}
        k'=\delta_0-k_0,
    \end{equation}
    in the sense of distributions. In particular, $k'$ is a finite signed measure. Changing variables in \eqref{eq:temporal-vector-fields} gives
    \[
        S_aX_F(S_{-a}z) =\int_{\R}k(t+a)S_{-t}X_P(S_tz)\,dt.
    \]
    For each $z\in X^s$, the integral on the right is strongly differentiable in $a$, with derivative at $a=0$ given by
    \[
        X_P(z)-\int_{\R}k_0(t)S_{-t}X_P(S_tz)\,dt=X_V(z).
    \]
    Indeed, the function $t\mapsto S_{-t}X_P(S_tz)$ is bounded and continuous with values in $X^s$. Since the translation difference of $k$ is an integral of translates of the measure $k'$, the assertion follows from \eqref{eq:kernel-measure} and dominated convergence. For $z\in\Dom(L;X^s)$, the derivative of $X_F(S_{-a} z)$ at $a=0$ is $DX_F(z)[Lz]$. Since
    \[
        \frac{S_aX_F(z)-X_F(z)}{a} =\frac{S_aX_F(S_{-a}z)-X_F(z)}{a} -S_a\frac{X_F(S_{-a}z)-X_F(z)}{a},
    \]
    the quotient on the left converges in $X^s$ to $X_V(z)-DX_F(z)[Lz]$ as $a\to0$. Since $-L$ generates $(S_a)_{a\in\R}$ on $X^s$, it follows that $X_F(z)\in\Dom(L;X^s)$ and \eqref{eq:temporal-commutator} holds.

    For $u,v\in X^{s+1}$, \eqref{eq:temporal-commutator} gives
    \[
        LX_F(u)-LX_F(v) =DX_F(u)[L(u-v)] +(DX_F(u)-DX_F(v))[Lv] -(X_V(u)-X_V(v)).
    \]
    Since $\|Lu\|_{X^s}=\|u\|_{X^{s+1}}$, the polynomial bounds on $X^s$ yield
    \[
        \|X_F(u)-X_F(v)\|_{X^{s+1}} \lesssim_B\|u-v\|_{X^{s+1}}
    \]
    for $\|u\|_{X^{s+1}},\|v\|_{X^{s+1}}\le B$. Thus $X_F$ generates a local flow on $X^{s+1}$ which agrees with the flow on $X^s$ by uniqueness.

    For $z\in X^{s+1}$, set $y(\tau)=\Phi_F^\tau(z)$. Applying $L$ to the integral equation for $y$ gives
    \[
        Ly(\tau)=Lz+\int_0^\tau LX_F(y(\theta))\,d\theta.
    \]
    As long as $\|y(\tau)\|_{X^s}\le r$, \eqref{eq:temporal-commutator} gives
    \[
        \begin{aligned}
            \|X_F(y(\tau))\|_{X^{s+1}} &\le \|DX_F(y(\tau))\|_{\mathcal L(X^s)} \|y(\tau)\|_{X^{s+1}} +\|X_V(y(\tau))\|_{X^s}\\
            &\le C_r(1+\|y(\tau)\|_{X^{s+1}}).
        \end{aligned}
    \]
    Therefore,
    \[
        \norm{Ly(\tau)}_{X^s} \le \norm{Lz}_{X^s} +C_r\int_0^\tau \bigl(1+\norm{Ly(\theta)}_{X^s}\bigr)\,d\theta
    \]
    for $\tau\ge0$ as long as the trajectory remains in this ball. Gronwall's inequality in both time directions yields
    \[
        1+\|y(\tau)\|_{X^{s+1}} \le (1+\|z\|_{X^{s+1}})e^{C_r|\tau|}.
    \]
    Hence the flow preserves $X^{s+1}=\Dom(L;X^s)$ as long as the trajectory remains in this ball.

    For $z\in\Dom(L;X^s)$, the invariance just proved and the symplecticity of $\Phi_F^\tau$ give
    \[
        X_{H\circ\Phi_F^\tau}(z) =(D\Phi_F^\tau(z))^{-1}X_H(\Phi_F^\tau(z)).
    \]
    For every $w$ in the ball in $X^s$, the chain rule and \eqref{eq:temporal-homological} give
    \[
        \frac{d}{d\theta}H_0(\Phi_F^\theta(w)) =dH_0(\Phi_F^\theta(w))[X_F(\Phi_F^\theta(w))] =-V(\Phi_F^\theta(w)).
    \]
    Integrating in $\theta$ yields
    \begin{equation}\label{eq:bounded-quadratic-correction}
        H_0\circ\Phi_F^\tau-H_0 =-\int_0^\tau V\circ\Phi_F^\theta\,d\theta.
    \end{equation}
    Hence
    \[
        H\circ\Phi_F^\tau =H_0+G\circ\Phi_F^\tau -\int_0^\tau V\circ\Phi_F^\theta\,d\theta.
    \]
    By the pullback formula, the transformed equation takes the form
    \[
        w_t=Lw+\widetilde g(w),
    \]
    where
    \[
        \widetilde g(w) =(D\Phi_F^\tau(w))^{-1}g(\Phi_F^\tau(w)) -\int_0^\tau (D\Phi_F^\theta(w))^{-1} X_V(\Phi_F^\theta(w))\,d\theta.
    \]
    In particular, $\widetilde g$ is smooth on the ball in $X^s$. The conjugacy for strong solutions follows from the pullback formula and extends to mild solutions in $X^s$ by density of $\Dom(L;X^s)$ and continuous dependence on the initial data.

\end{proof}

The preceding two lemmas allow the homological equation to be solved successively at each degree of the Taylor expansion of $G$. The next proposition combines the corresponding changes of variables to put $H$ in normal form through degree $M$ and gives estimates for the transformation and the remainder vector field.

\begin{proposition}\label{prop:temporal-nf}
    For every integer $M\ge4$, there exists a real local symplectic diffeomorphism $\Phi_M$, defined on sufficiently small balls in $X^b$ and $X^{s_c}$ and agreeing on their intersection, such that
    \begin{equation}\label{eq:temporal-normal-form}
        H\circ\Phi_M =H_0+\mathcal Q_M+\mathcal R_M, \qquad \mathcal Q_M=\sum_{q=4}^{M}Q_q.
    \end{equation}
    For $4\le q\le M$, $Q_q$ is real and homogeneous of degree $q$, with all its monomials satisfying $|\Theta|\le2$. Its vector field is a bounded polynomial on both spaces.

    For $s\in\{b,s_c\}$,
    \[
        \norm{\Phi_M(z)-z}_{X^s}\lesssim_M\norm{z}_{X^s}^{3},\qquad \norm{D\Phi_M(z)-I}_{\mathcal L(X^s)} \lesssim_M\norm{z}_{X^s}^{2}.
    \]
    The same estimates hold for $\Phi_M^{-1}$. The vector field $R_M=X_{\mathcal R_M}$ is $C^\infty$ on a ball of radius $\rho_M$ in $X^s$ and vanishes to order $M$ at zero. More precisely, for each fixed $J\ge0$, there exists $\rho_{M,J}\le\min\{\rho_M,1\}$ such that, for all $0\le j\le J$ and all $z$ with $\norm{z}_{X^s}\le\rho_{M,J}$,
    \begin{equation}\label{eq:temporal-remainder-jets}
        \norm{D^jR_M(z)}_{\mathcal L^j(X^s;X^s)} \lesssim_{M,J,s}\norm{z}_{X^s}^{\max(M-j,0)}.
    \end{equation}
    If $z$ solves \eqref{eq:abstract-evolution}, then $w=\Phi_M^{-1}(z)$ satisfies
    \begin{equation}\label{eq:temporal-transformed-equation}
        w_t=Lw+X_{\mathcal Q_M}(w)+R_M(w).
    \end{equation}
\end{proposition}
\begin{proof}
    The normal form is constructed by induction on the degree $q$, starting at $q=4$. At each step, all terms of degree at most $M$ are retained explicitly, while the remainder has a smooth vector field vanishing to order $M$ at zero. By Assumption~\ref{ass:nonlinear}, the Taylor expansion of $G$ through degree $M$ has a remainder whose vector field vanishes to order $M$. This requires no analyticity of $G$.

    Suppose that the terms of degrees less than $q$ have already been transformed, where $4\le q\le M$. Denote by $P_q$ the homogeneous part of degree $q$ of the current Hamiltonian and set $Q_q=\mathcal T P_q$ and $F_q=\mathcal I P_q$. By Lemma~\ref{lem:temporal-domain}, after shrinking the balls if necessary, $\Phi_{F_q}^1$ is a real local symplectic diffeomorphism with inverse $\Phi_{F_q}^{-1}$. Since the vector fields agree on the common domain, uniqueness in $X^b$ implies that the two flows agree there. If $P_q=0$, no change of variables is needed.

    To determine the terms of degree at most $q$ after this change of variables, set $\operatorname{ad}_F P=\{P,F\}$. For any integer $N\ge1$, the Lie expansion with integral remainder reads
    \[
        P\circ\Phi_F^1 =\sum_{j=0}^{N-1}\frac1{j!}\operatorname{ad}_F^jP +\frac1{(N-1)!}\int_0^1(1-\tau)^{N-1} (\operatorname{ad}_F^NP)\circ\Phi_F^\tau\,d\tau.
    \]
    For $P=H_0$ and $F=F_q$, the first bracket is $-(P_q-Q_q)$ by \eqref{eq:temporal-homological}. All subsequent brackets involve only Hamiltonians with bounded polynomial vector fields, so no further application of $L$ is needed. Since the Poisson bracket of two homogeneous Hamiltonians of degrees $p$ and $q$ has degree $p+q-2$, and the nonlinear terms have degree at least four, the term of degree $q$ becomes $P_q-(P_q-Q_q)=Q_q$, while all terms of lower degree remain unchanged. The resulting homogeneous terms still have bounded polynomial vector fields on both spaces. By Lemma~\ref{lem:temporal-inverse}, $Q_q$ is real and homogeneous of degree $q$, and every monomial in $Q_q$ satisfies $|\Theta|\le2$. This completes the induction step for the homogeneous terms.

    It remains to control the remainder at each step. Since $X_{F_q}(0)=0$, uniqueness gives $\Phi_{F_q}^\tau(0)=0$. By smoothness of the flow, on a sufficiently small ball in $X^s$ and uniformly for $|\tau|\le1$,
    \[
        \norm{\Phi_{F_q}^\tau(z)}_{X^s} \lesssim \norm{z}_{X^s}, \qquad \norm{D\Phi_{F_q}^\tau(z)}_{\mathcal L(X^s)} +\norm{(D\Phi_{F_q}^\tau(z))^{-1}}_{\mathcal L(X^s)} \lesssim 1.
    \]
    For any Hamiltonian $B$ whose vector field satisfies $\norm{X_B(z)}_{X^s}\lesssim\norm{z}_{X^s}^M$, the pullback formula therefore gives
    \[
        \norm{X_{B\circ\Phi_{F_q}^\tau}(z)}_{X^s} \lesssim \norm{X_B(\Phi_{F_q}^\tau(z))}_{X^s} \lesssim \norm{z}_{X^s}^M.
    \]
    Apply this estimate first with $\tau=1$ and $B=\mathcal E_M^{(q-1)}$, the scalar remainder before the current step. Its vector field satisfies the required bound by induction. For each homogeneous term $P$ of degree $p\le M$, including $H_0$ for $p=2$, take
    \[
        N=\left\lceil\frac{M+1-p}{q-2}\right\rceil
    \]
    in the Lie expansion. The same estimate applies with $B=\operatorname{ad}_{F_q}^N P$, since this bracket, if nonzero, has degree $p+N(q-2)\ge M+1$. Integrating the uniform bound in $\tau$ and adding the transformed previous remainder gives
    \[
        \|X_{\mathcal E_M^{(q)}}(z)\|_{X^s} \lesssim \|z\|_{X^s}^M.
    \]
    Differentiation under the integral sign gives smoothness of this vector field, completing the induction step.

    Iterating from $q=4$ to $q=M$ gives \eqref{eq:temporal-normal-form} with
    \[
        \Phi_M=\Phi_{F_4}^1\circ\cdots\circ\Phi_{F_M}^1, \qquad \mathcal R_M=\mathcal E_M^{(M)}.
    \]
    Thus $\Phi_M$ is a real local symplectic diffeomorphism whose restrictions agree on the intersection of the two balls. Moreover, $\|R_M(z)\|_{X^s}\lesssim\|z\|_{X^s}^M$. Since $R_M$ is smooth, Taylor expansion along lines and polarization give $D^jR_M(0)=0$ for $0\le j<M$. For $j<M$, Taylor's formula with integral remainder applied to $D^jR_M$ yields
    \[
        \norm{D^jR_M(z)}_{\mathcal L^j(X^s;X^s)} \le \frac{\norm{z}_{X^s}^{M-j}}{(M-j)!} \sup_{0\le t\le1} \norm{D^MR_M(tz)}_{\mathcal L^M(X^s;X^s)}.
    \]
    By continuity at zero, the derivatives of $R_M$ of orders $M$ through $\max\{M,J\}$ are uniformly bounded on a sufficiently small ball. Together with the preceding inequality, this proves \eqref{eq:temporal-remainder-jets}.

    To estimate the change of variables and its inverse, integrate the flow equation and its variational equation. The preceding uniform bounds give, for $|\tau|\le1$,
    \[
        \begin{aligned}
            \norm{\Phi_{F_q}^\tau(z)-z}_{X^s} &\lesssim |\tau|\norm{z}_{X^s}^{q-1},\\
            \norm{D\Phi_{F_q}^\tau(z)-I}_{\mathcal L(X^s)} &\lesssim |\tau|\norm{z}_{X^s}^{q-2}.
        \end{aligned}
    \]
    Since $q\ge4$, taking $\tau=1$ and $\tau=-1$ gives the asserted bounds for each map and its inverse. Summing the displacements and applying the chain rule gives the same bounds for $\Phi_M$ and its inverse
    \[
        \Phi_M^{-1}=\Phi_{F_M}^{-1}\circ\cdots\circ\Phi_{F_4}^{-1}.
    \]
    The implicit constants depend only on the finite orders under consideration and the fixed spectral and nonlinear data. The remainder estimates use only the bounds on $X^b$ and $X^{s_c}$.

    Finally, applying the conjugacy in Lemma~\ref{lem:temporal-domain} at each step gives \eqref{eq:temporal-transformed-equation} for $w=\Phi_M^{-1}(z)$, both for strong and for mild solutions, as long as the changes of variables are defined.
\end{proof}

Even for a fixed degree $q$, the polynomial $Q_q$ may involve infinitely many modes. To study their interactions, it is convenient to group the modes into the spectral packets introduced in Section~\ref{sec:abstract}.

\subsection{Localization of the packet coefficients}

The restriction $|\Theta|\le2$ on the monomials of $Q_q$ yields localization estimates of arbitrary order for its packet coefficients. For $\boldsymbol k=(k_1,\ldots,k_q)$, denote by $k_1^*\ge\cdots\ge k_q^*$ the decreasing rearrangement of the packet indices and set
\[
    \Gamma_{\boldsymbol k}=\sum_{\boldsymbol\varsigma\in\{\pm1\}^q}\ang{\varsigma_1k_1+\cdots+\varsigma_qk_q}^{-3},\qquad \ang{x}=(1+x^2)^{1/2}.
\]
Given a real homogeneous Hamiltonian $P$ of degree $q$ and $\boldsymbol\sigma\in\{\pm1\}^q$, denote by $P_{\boldsymbol k}^{\boldsymbol\sigma}$ the complex multilinear coefficient obtained by restricting the symmetric real polarization of $P$ to $E_{k_1}\times\cdots\times E_{k_q}$ and taking the component with signs $\boldsymbol\sigma$. The signs $+1$ and $-1$ correspond to the complex linear and antilinear parts, respectively, with the arguments in the latter conjugated.

For $q\ge3$, these are precisely the coefficients in the expansion~\cite[Eq.~(26)]{BBGI}, as is seen by writing $z=\sum_k\Pi_k z$ for finitely supported $z$ and expanding by multilinearity.

\begin{lemma}\label{lem:temporal-localization}
    Let $q\ge2$ and consider a real homogeneous Hamiltonian $P$ of degree $q$ with bounded polynomial vector field on $X^b$. Set $\|X_P\|_b=\sup_{\|z\|_{X^b}\le1}\|X_P(z)\|_{X^b}$. For $u_\ell\in E_{k_\ell}$, $1\le\ell\le q$,
    \begin{equation}\label{eq:largest-slot}
        |P_{\boldsymbol k}^{\boldsymbol\sigma}(u_1,\ldots,u_q)| \lesssim_q\|X_P\|_b\left(\frac{k_2^*}{k_1^*}\right)^b \prod_{\ell=3}^q(k_\ell^*)^b \prod_{\ell=1}^q\norm{u_\ell}_{\mathcal H}.
    \end{equation}
    If every monomial of $P$ satisfies $|\Theta|\le2$, then for every $n\ge0$,
    \begin{equation}\label{eq:temporal-all-localization}
        |P_{\boldsymbol k}^{\boldsymbol\sigma}(u_1,\ldots,u_q)| \lesssim_{q,n}\|X_P\|_b\Gamma_{\boldsymbol k} \left(\frac{k_2^*}{k_1^*}\right)^n \prod_{\ell=3}^q(k_\ell^*)^b \prod_{\ell=1}^q\norm{u_\ell}_{\mathcal H}.
    \end{equation}
    In particular, for each $Q_q$ in Proposition~\ref{prop:temporal-nf} and every $n\ge0$,
    \[
        Q_q\in\mathscr H_q^{b,n},\qquad \|Q_q\|_{\mathscr H_q^{b,n}} \lesssim_{q,n,\Lambda}\|X_{Q_q}\|_b,
    \]
    where the polynomial class and its norm are defined in \cite[Definitions~5.12 and~5.13]{BBGI}.
\end{lemma}
\begin{proof}

    Let $T$ and $A$ be the symmetric real polarizations of $P$ and $\nabla P=2\ii X_P=2\partial_{\bar z}P$, respectively, where the gradient is taken with respect to the real inner product on $\mathcal H$. The polarization identity gives
    \[
        \norm{A}_{\mathcal L^{q-1}(X^b;X^b)} \lesssim_q \sup_{\norm{z}_{X^b}\le1}\norm{\nabla P(z)}_{X^b} =2\|X_P\|_b.
    \]
    Polarizing $dP(z)[v]=qT(z,\ldots,z,v)$ in $z$ gives
    \[
        T(u_1,\ldots,u_q) =\frac1q\operatorname{Re} \langle A(u_2,\ldots,u_q),u_1\rangle_{\mathcal H}.
    \]
    By symmetry, assume $k_1\ge\cdots\ge k_q$. Weighted Cauchy-Schwarz and the packet norm equivalence give
    \[
        \begin{aligned}
            |T(u_1,\ldots,u_q)| &\le \frac1q\norm{u_1}_{X^{-b}} \norm{A(u_2,\ldots,u_q)}_{X^b}\\
            &\lesssim_q \|X_P\|_b \norm{u_1}_{X^{-b}} \prod_{\ell=2}^q\norm{u_\ell}_{X^b}\\
            &\lesssim_q \|X_P\|_b \left(\frac{k_2}{k_1}\right)^b \prod_{\ell=3}^q k_\ell^b \prod_{\ell=1}^q\norm{u_\ell}_{\mathcal H}.
        \end{aligned}
    \]

    For $\boldsymbol\sigma\in\{\pm1\}^q$, set
    \[
        T_{\boldsymbol\sigma}(u_1,\ldots,u_q) =2^{-q}\sum_{\delta\in\{0,1\}^q} \left(\prod_{\ell=1}^q (-\ii\sigma_\ell)^{\delta_\ell}\right) T(\ii^{\delta_1}u_1,\ldots,\ii^{\delta_q}u_q).
    \]
    Then $T=\sum_{\boldsymbol\sigma}T_{\boldsymbol\sigma}$, where the $\ell$th argument is complex linear for $\sigma_\ell=1$ and antilinear for $\sigma_\ell=-1$. Since $T$ is real valued, $T_{-\boldsymbol\sigma}=\overline{T_{\boldsymbol\sigma}}$.

    With $C_+u=u$ and $C_-u=\bar u$, the complex multilinear coefficients are
    \[
        P_{\boldsymbol k}^{\boldsymbol\sigma}(u_1,\ldots,u_q) =T_{\boldsymbol\sigma}(C_{\sigma_1}u_1,\ldots, C_{\sigma_q}u_q).
    \]
    Each of the $2^q$ terms satisfies the preceding bound for $T$, since $\ii$ and conjugation act isometrically on each packet. This proves \eqref{eq:largest-slot}.

    Symmetry of $T$ gives invariance under simultaneous permutations of the packet indices, signs and arguments. Since $C_{-\sigma}u=C_\sigma\bar u$,
    \[
        P_{\boldsymbol k}^{-\boldsymbol\sigma}(u_1,\ldots,u_q) =\overline{P_{\boldsymbol k}^{\boldsymbol\sigma} (\bar u_1,\ldots,\bar u_q)}.
    \]

    Suppose now that every monomial of $P$ satisfies $|\Theta|\le2$. If $P_{\boldsymbol k}^{\boldsymbol\sigma}$ is nonzero, at least one monomial in the corresponding finite sum has $|\sum\sigma_\ell\omega_{j_\ell}|\le2$ with $j_\ell\in\mathcal C_{k_\ell}$. Since $|\omega_{j_\ell}-\Upsilon k_\ell|\le C_\Lambda$ by Assumption~\ref{ass:spectral}, it follows that
    \[
        \left|\sum_{\ell=1}^q\sigma_\ell k_\ell\right| \le \Upsilon^{-1}(2+qC_\Lambda), \qquad \Gamma_{\boldsymbol k}\ge c_{q,\Lambda}>0.
    \]

    Choosing $m$ with $k_m=k_1^*$ gives
    \[
        k_1^* \le \left|\sum_{\ell=1}^q\sigma_\ell k_\ell\right| +\sum_{\ell\ne m}k_\ell \le \Upsilon^{-1}(2+qC_\Lambda)+(q-1)k_2^* \lesssim_{q,\Lambda} k_2^*.
    \]
    Thus $k_2^*/k_1^*\asymp_{q,\Lambda}1$ and
    \[
        \left(\frac{k_2^*}{k_1^*}\right)^b \lesssim_{q,n,\Lambda} \Gamma_{\boldsymbol k} \left(\frac{k_2^*}{k_1^*}\right)^n.
    \]
    Combining this with \eqref{eq:largest-slot} proves \eqref{eq:temporal-all-localization} without using the nonresonance condition \eqref{eq:nr}.
\end{proof}

\begin{remark}[Choice of indices in the estimates of BBGI]
    By \cite[Theorem~6.4]{BBGI}, the coefficient exponent must satisfy $\nu\ge\alpha$. Since $\alpha=1$ and $k_\ell\ge1$, the estimate \eqref{eq:temporal-all-localization} remains valid with $b$ replaced in the product by $\nu=\max(b,1)$, independently of $q$ and $n$. The regularity condition $s_c\ge\nu+2$ required by \cite[Proposition~6.8]{BBGI} is included in Assumption~\ref{ass:nonlinear}. For $s=s_c+J$, the choice $n\ge s+K+2$ meets the requirements of both the normal form and the energy estimates in \cite{BBGI}.
\end{remark}

Let $\nu=\max\{b,1\}$ and fix $\sigma\ge1+\nu$. For any $n\ge\sigma$, Lemma~\ref{lem:temporal-localization} and the preceding remark give $Q_q\in\mathscr H_q^{\nu,n}$. By \cite[Lemma~5.16 and Remark~5.17]{BBGI}, for $4\le q\le M$ and $z\in X^\sigma$,
\[
    \norm{X_{Q_q}(z)}_{X^\sigma} \lesssim_{q,\sigma,n,\Lambda} \|Q_q\|_{\mathscr H_q^{\nu,n}} \norm{z}_{X^\sigma}\norm{z}_{X^{1+\nu}}^{q-2}.
\]
Hence $X_{\mathcal Q_M}=\sum_{q=4}^M X_{Q_q}$ is a smooth polynomial map from $X^\sigma$ to $X^\sigma$.

No such mapping property is assumed for $g$ or $R_M$, and $\Phi_M$ need not preserve $X^\sigma$. Sections~\ref{sec:time-jet-preparation} and~\ref{sec:dyn-preparation} recover the required spectral regularity from time derivatives, using only \eqref{eq:temporal-remainder-jets} on $X^{s_c}$ for $R_M$.

\section{Preparation of initial data from time jets}\label{sec:time-jet-preparation}

The change of variables $w=\Phi_M^{-1}(z)$ in Proposition~\ref{prop:temporal-nf} preserves time regularity in $X^{s_c}$, but need not preserve the higher spectral spaces. The time derivatives of $w$ at $t=0$ will be used to decompose $w(0)$ into a vector in $X^{s_c+K}$ and a small error in $X^{s_c}$. For this purpose, recall that $L^{-1}:X^s\longrightarrow X^{s+1}$ is bounded for every $s\in\R$ and that
\begin{equation}\label{eq:jets-inverse-linear}
    \Dom(L^a;X^{s_c})=X^{s_c+a}
\end{equation}
for every integer $a\ge0$.

\subsection{Time regularity and interpolation}

Consider first the equation $z_t=Lz+g(z)$ on a Banach space $X$, where $L$ generates a strongly continuous group on $X$. A mild solution on an interval $I$ is a function $z\in C(I;X)$ with values in the domain of $g$ such that
\[
    z(t)=e^{(t-t_*)L}z(t_*)+ \int_{t_*}^t e^{(t-\tau)L}g(z(\tau))\,d\tau, \qquad t,t_*\in I.
\]
The first step is to identify the initial jets in \eqref{eq:nonlinear-jet-domain} with the time derivatives of $z$.

\begin{lemma}\label{lem:jet-domain}
    Suppose that $g$ is smooth in a neighborhood of $z_0\in X$. Fix an integer $N\ge0$ and set $z_0^{(0)}=z_0$. For $N\ge1$, assume that the initial jets through order $N$ satisfy \eqref{eq:nonlinear-jet-domain}, with $X^{s_c+1}$ and $X^{s_c}$ replaced by $\Dom(L)$ and $X$, respectively. Then, on some interval $I$ containing zero, the mild solution with $z(0)=z_0$ satisfies
    \[
        z\in C^N(I;X),\qquad z^{(j)}(0)=z_0^{(j)},\qquad 0\le j\le N.
    \]
    Conversely, if $z\in C^N(I;X)$ is a mild solution, then $z^{(j)}(0)$, $0\le j\le N$, satisfy the same domain conditions and recursion.

    If $z$ remains in a ball on which the required derivatives of $g$ are bounded, the $C^N$ regularity persists on every finite subinterval of the interval of existence.
\end{lemma}
\begin{proof}
    Local existence of a mild solution follows from the local Lipschitz continuity of $g$. This proves the assertion for $N=0$.

    Suppose first that $z_0\in\Dom(L)$. By the mild identity,
    \[
        \frac{z(h)-z(0)}{h}\longrightarrow Lz_0+g(z_0)\quad\text{in }X\quad\text{as }h\to0.
    \]
    Subtracting the mild identities for $z(t+h)$ and $z(t)$ with initial times $h$ and $0$, respectively, gives
    \begin{equation*}
        \frac{z(t+h)-z(t)}h =e^{tL}\frac{z(h)-z(0)}h \quad+\int_0^t e^{(t-s)L} \frac{g(z(s+h))-g(z(s))}h\,ds.
    \end{equation*}
    By the mean value formula and Gronwall's inequality, these difference quotients converge uniformly on a smaller compact time interval to the unique solution of
    \[
        y(t)=e^{tL}(Lz_0+g(z_0)) +\int_0^t e^{(t-s)L}Dg(z(s))y(s)\,ds.
    \]
    Thus $z$ is of class $C^1$ and $z'(0)=Lz_0+g(z_0)$. No invariance of $\Dom(L)$ under $g$ is required.

    Suppose that $z\in C^j(I;X)$ and $z^{(\ell)}(0)=z_0^{(\ell)}$ for $0\le\ell\le j$. Applying $\partial_h^\ell$ to the translated mild identity for $z(t+h)$ and setting $h=0$ gives
    \[
        z^{(\ell)}(t)=e^{tL}z_0^{(\ell)}+ \int_0^t e^{(t-s)L} g_\ell(z(s),\ldots,z^{(\ell)}(s))\,ds.
    \]
    Thus $(z,\ldots,z^{(j)})$ is a mild solution of a semilinear system on $X^{j+1}$ with generator $\operatorname{diag}(L,\ldots,L)$ and smooth nonlinear terms $g_0,\ldots,g_j$. For $j<N$, all its initial values belong to $\Dom(L)$ by assumption. Applying the preceding argument to this system gives $z\in C^{j+1}(I;X)$ and $z^{(j+1)}(0)=z_0^{(j+1)}$. The induction ends at $j=N-1$ and requires only $z_0^{(N)}\in X$.

    Conversely, suppose that $z\in C^N(I;X)$ is a mild solution and set $z_0^{(j)}=z^{(j)}(0)$ for $0\le j\le N$. For $j<N$, taking the difference quotient at zero in the mild identity for $z^{(j)}$ gives, in $X$,
    \[
        \frac{e^{hL}z_0^{(j)}-z_0^{(j)}}{h} \longrightarrow z_0^{(j+1)}-g_j(z_0^{(0)},\ldots,z_0^{(j)}).
    \]
    By the definition of the generator, $z_0^{(j)}\in\Dom(L)$ and the limit equals $Lz_0^{(j)}$. This proves the recursion.

    To prove persistence, set $Z_j=z^{(j)}$ for $1\le j\le N$. By the chain rule, $Z_j$ satisfies
    \begin{equation}\label{eq:jets-variational-persistence}
        \partial_t Z_j=LZ_j+Dg(z)Z_j+ \mathcal B_j(z,Z_1,\ldots,Z_{j-1}),
    \end{equation}
    in the mild sense, with $\mathcal B_1=0$. Since the equation is linear in $Z_j$ and $\mathcal B_j$ involves only lower order derivatives of $z$, the variation of constants formula and Gronwall's inequality give successive bounds for $Z_1,\ldots,Z_N$ on each finite interval. These bounds may depend on the length of the interval. At a finite endpoint, the integral identities give continuous extensions of the $Z_j$, and the closedness of $L$ preserves the domain conditions and the recursion. The local argument then applies at this endpoint.

    The same argument applies to any higher finite order for which the initial jets exist. Indeed, on a compact interval $I$, the derivatives of $g$ are bounded on the compact set $z(I)$.
\end{proof}

For $L=-\ii\Lambda$ on $X^{s_c}$, the invertibility of $L$ allows the last initial jet to be prescribed. This gives nonzero data satisfying \eqref{eq:nonlinear-jet-domain}.

\begin{lemma}\label{lem:nontrivial-jet-data}
    Under Assumption~\ref{ass:nonlinear}, for every integer $N\ge1$ and every $\delta>0$, there exists
    \[
        z_0\in\mathcal D_g^N(X^{s_c})\setminus\{0\}, \qquad \mathfrak J_N(z_0)<\delta.
    \]
\end{lemma}
\begin{proof}
    Fix $N\ge1$. Prescribe $z_0^{(N)}=\xi\in X^{s_c}$ and apply $L^{-1}$ to \eqref{eq:nonlinear-jet-domain} to obtain
    \[
        z_0^{(j)}-L^{-1}z_0^{(j+1)} +L^{-1}g_j(z_0^{(0)},\ldots,z_0^{(j)})=0, \qquad 0\le j<N.
    \]
    Since $L^{-1}:X^{s_c}\to X^{s_c+1}$ is bounded, these equations define a smooth system near the origin in $(X^{s_c})^N$ for the unknowns $(z_0^{(0)},\ldots,z_0^{(N-1)})$, with parameter $\xi$.

    Since $g(0)=Dg(0)=0$, \eqref{eq:abstract-jet-expression} gives $g_j(0)=Dg_j(0)=0$ for $0\le j<N$. The linearization at zero with respect to these $N$ unknowns is a bounded upper triangular block operator with identity blocks on the diagonal and is therefore invertible. The implicit function theorem gives a smooth family of solutions
    \[
        (z_0^{(0)}(\xi),\ldots,z_0^{(N-1)}(\xi)), \qquad z_0(\xi):=z_0^{(0)}(\xi)
    \]
    for $\xi$ sufficiently close to zero, with $z_0^{(j)}(0)=0$. By \eqref{eq:jets-inverse-linear}, the equations above give $z_0^{(j)}(\xi)\in X^{s_c+1}$ for $0\le j<N$. Hence $z_0(\xi)\in\mathcal D_g^N(X^{s_c})$.

    If $z_0(\xi)=0$, the recursion \eqref{eq:nonlinear-jet-domain} gives $z_0^{(j)}(\xi)=0$ for all $0\le j\le N$, and thus $\xi=0$. Moreover, by continuity,
    \[
        \mathfrak J_N(z_0(\xi))\longrightarrow0 \qquad\text{as }\xi\to0.
    \]
    It suffices to choose $\xi\ne0$ sufficiently small.
\end{proof}

The initial bounds in \eqref{eq:abstract-data} concern the jets through orders $J$ and $J+2K$. The preparation of the initial datum will require an estimate at the intermediate order $J+K$, obtained by interpolation in time.

\begin{lemma}\label{lem:jet-interpolation}
    Under Assumption~\ref{ass:nonlinear}, fix integers $J\ge0$, $K\ge1$ and a bound $B>0$. Suppose
    \[
        z_0\in\mathcal D_g^{J+2K}(X^{s_c}),\qquad \mathfrak J_J(z_0)\le\varepsilon,\qquad \mathfrak J_{J+2K}(z_0)\le B.
    \]
    For sufficiently small $\varepsilon>0$, the corresponding local mild solution satisfies
    \begin{equation}\label{eq:small-intermediate-jets}
        \max_{0\le j\le J}\norm{z^{(j)}(0)}_{X^{s_c}}\le\varepsilon, \qquad \max_{0\le j\le J+K}\norm{z^{(j)}(0)}_{X^{s_c}} \le C_{J,K,B}\sqrt\varepsilon.
    \end{equation}
    For any fixed smooth local diffeomorphism $\Phi$ of $X^{s_c}$ with $\Phi(0)=0$, the same estimates hold for $\Phi^{-1}(z(t))$ up to fixed multiplicative constants.
\end{lemma}
\begin{proof}
    The first estimate follows from Lemma~\ref{lem:jet-domain} and the definition of $\mathfrak J_J$. For the second, consider the system for $(z,z_t,\ldots,z^{(J)})$ in the proof of that lemma. Since $K\ge1$, all its initial values belong to $\Dom(L;X^{s_c})$. Each $g_j$ is smooth and vanishes to order at least three in $(z,\ldots,z^{(j)})$ at the origin. For sufficiently small $\varepsilon$, the mild formulation gives existence on $[-1,1]$ and
    \[
        \max_{0\le j\le J}\sup_{|t|\le1} \norm{z^{(j)}(t)}_{X^{s_c}}\le C_J\varepsilon.
    \]
    Using $\mathfrak J_{J+2K}(z_0)\le B$ in \eqref{eq:jets-variational-persistence} gives
    \[
        \sup_{|t|\le1}\norm{z^{(J+2K)}(t)}_{X^{s_c}} \le C_{J,K,B}.
    \]
    Indeed, for $j=J+1,\ldots,J+2K$, the coefficient $Dg(z)$ is bounded on $[-1,1]$ and the remaining nonlinear terms involve only derivatives of orders less than $j$. Induction using the mild form of \eqref{eq:jets-variational-persistence} therefore gives the bound on the whole interval, even for large $B$.

    Set $y(t)=z^{(J)}(t)$ and $n=2K$. For each integer $0\le a<n$, choose $\varphi_a\in C_c^\infty((-1,1))$ such that
    \[
        \int t^\ell\varphi_a(t)\,dt=a!\,\delta_{a\ell}, \qquad 0\le\ell<n.
    \]
    Such functions exist since the moment functionals are linearly independent. For $0<h\le1$, integration of Taylor's formula for $y(ht)$ against $\varphi_a$ leaves only $h^ay^{(a)}(0)$ from the Taylor polynomial of degree $n-1$. The preceding bounds for $y$ and $y^{(n)}$ thus give
    \[
        \norm{y^{(a)}(0)}_{X^{s_c}} \le C_{J,K,B}\bigl(\varepsilon h^{-a}+h^{n-a}\bigr).
    \]
    Taking $h=\varepsilon^{1/n}$ gives the bound $C_{J,K,B}\varepsilon^{1-a/(2K)}\le C_{J,K,B}\sqrt\varepsilon$ for $0\le a\le K$. Together with the first estimate, this proves \eqref{eq:small-intermediate-jets}.

    Since $\Phi^{-1}(0)=0$, $\Phi^{-1}(z_0)=O(\varepsilon)$ in $X^{s_c}$. For $j\ge1$, each term in the chain rule for $\partial_t^j\Phi^{-1}(z(t))$ at $t=0$ is a bounded differential of $\Phi^{-1}$ at $z_0$ applied to one or more derivatives of $z$ of orders between $1$ and $j$. Hence the bound is $O(\varepsilon)$ for $j\le J$ and $O(\sqrt\varepsilon)$ for $j\le J+K$.
\end{proof}

The preparation argument below uses a common bound $C_0\delta$ for the time jets. In the proof of Theorem~\ref{thm:abstract}, this bound is $C\sqrt\varepsilon$ for the initial jets through order $J+K$ and $A\varepsilon$ for the derivatives through order $J$ along the solution.

\subsection{Preparation of a finite sequence of jets}

Consider a polynomial vector field $Q$ vanishing to order at least three at the origin. Suppose that, for $0\le a\le K$, $Q$ restricts to a continuous polynomial map from $X^{s_c+a}$ into itself. The polynomial vector field $X_{\mathcal Q_M}$ in \eqref{eq:temporal-transformed-equation} has this property.

For $V_0,\ldots,V_j\in X^{s_c}$, define $Q_j$ as in \eqref{eq:abstract-jet-expression} by
\begin{equation}\label{eq:jets-Qj-definition}
    Q_j(V_0,\ldots,V_j) :=\left.\frac{d^j}{dt^j} Q\left(\sum_{a=0}^j\frac{t^a}{a!}V_a\right)\right|_{t=0}.
\end{equation}
In particular,
\[
    Q_0(V_0)=Q(V_0),\qquad Q_1(V_0,V_1)=DQ(V_0)V_1,
\]
and
\[
    Q_2(V_0,V_1,V_2) =DQ(V_0)V_2+D^2Q(V_0)[V_1,V_1].
\]
Here the index $j$ denotes the order of differentiation in time. In \eqref{eq:temporal-normal-form}, the index $q$ of $Q_q$ denotes the degree of a homogeneous Hamiltonian.

For $s=s_c+a$, $0\le a\le K$, the polynomial $Q_j$ on $(X^s)^{j+1}$ vanishes to order at least three at the origin. Thus, for $0\le j\le K$, polarization or direct expansion gives
\begin{align}
    \|Q_j(V)\|_{X^s} &\le C_{K,s}\left(\max_{0\le a\le j}\|V_a\|_{X^s}\right)^3, \label{eq:jets-Qj-size}\\
    \|Q_j(V)-Q_j(\widetilde V)\|_{X^s} &\le C_{K,s}\rho^2 \max_{0\le a\le j}\|V_a-\widetilde V_a\|_{X^s}, \label{eq:jets-Qj-lip}
\end{align}
for $\max_{0\le a\le j}\{\|V_a\|_{X^s},\|\widetilde V_a\|_{X^s}\} \le\rho\le1$.

The next lemma gives a decomposition of the initial value for jets satisfying the recursion up to an error in $X^{s_c}$.

\begin{lemma}\label{lem:finite-jet-preparation}
    Fix integers $K\ge1$, $M\ge3$ and a constant $C_0>0$. Suppose that
    \[
        W_j\in \Dom(L;X^{s_c})\quad(0\le j<K),\qquad W_K\in X^{s_c}, \qquad \max_{0\le j\le K}\|W_j\|_{X^{s_c}}\le C_0\delta.
    \]
    Suppose further that, for $0\le j<K$, $F_j\in X^{s_c}$ and
    \begin{equation}\label{eq:jets-approximate-equations}
        LW_j=W_{j+1}-Q_j(W_0,\ldots,W_j)-F_j, \qquad \max_{j<K}\|F_j\|_{X^{s_c}}\le C_0\delta^M.
    \end{equation}
    For sufficiently small $\delta>0$, there exist $V_0\in X^{s_c+K}$ and $e_0\in X^{s_c}$ such that
    \begin{equation}\label{eq:jets-prepared-data}
        W_0=V_0+e_0,\qquad \|V_0\|_{X^{s_c+K}}\le C_K\delta, \qquad \|e_0\|_{X^{s_c}}\le C_K\delta^M.
    \end{equation}
    The constants depend only on $K,M,C_0,Q,\Lambda$. No additional regularity is required of $W_K$ or the $F_j$.
\end{lemma}
\begin{proof}
    Set $V_K=W_K$ and seek $V_0,\ldots,V_{K-1}$ satisfying
    \begin{equation}\label{eq:jets-exact-equations}
        LV_j=V_{j+1}-Q_j(V_0,\ldots,V_j),\qquad 0\le j<K.
    \end{equation}
    Since $Q_j$ depends on $V_0,\ldots,V_j$, these equations cannot in general be solved successively starting from $V_K$. Repeated substitution of $V_j=L^{-1}(V_{j+1}-Q_j(V))$ gives the fixed point equation $V=\mathcal T V$ on $(X^{s_c})^K$, where
    \begin{equation}\label{eq:jets-fixed-point-map}
        (\mathcal T V)_j =L^{-(K-j)}W_K -\sum_{\ell=j}^{K-1}L^{-(\ell-j+1)} Q_\ell(V_0,\ldots,V_\ell),\qquad 0\le j<K.
    \end{equation}
    Equip $(X^{s_c})^K$ with the maximum norm. On the ball of radius $B_K\delta\le1$, the boundedness of the inverse powers of $L$ and \eqref{eq:jets-Qj-size} and \eqref{eq:jets-Qj-lip} give
    \[
        \|\mathcal T V\|_{(X^{s_c})^K} \le C_K C_0\delta+C_K\|V\|_{(X^{s_c})^K}^3
    \]
    and
    \[
        \|\mathcal T V-\mathcal T\widetilde V\|_{(X^{s_c})^K} \le C_K B_K^2\delta^2 \|V-\widetilde V\|_{(X^{s_c})^K}.
    \]
    Choose $B_K$ so that $B_K\ge C_0$ and $C_K C_0\le B_K/2$. Then choose $\delta_0>0$ so small that $B_K\delta_0\le1$ and $C_K B_K^2\delta_0^2\le1/2$. For $0<\delta\le\delta_0$, the closed ball of radius $B_K\delta$ contains $W=(W_0,\ldots,W_{K-1})$. The map $\mathcal T$ sends this ball into itself and has Lipschitz constant at most $1/2$ there. Hence $\mathcal T$ has a unique fixed point $V$ in the ball.

    Each term in \eqref{eq:jets-fixed-point-map} contains at least one factor $L^{-1}$, so $V_j\in\Dom(L;X^{s_c})$ for $j<K$. Applying $L$ to the formula for $V_j$ and subtracting the formula for $V_{j+1}$ gives \eqref{eq:jets-exact-equations}.

    The same substitutions in \eqref{eq:jets-approximate-equations} give
    \[
        W_j=(\mathcal T W)_j -\sum_{\ell=j}^{K-1}L^{-(\ell-j+1)}F_\ell.
    \]
    Since $W$ and $V$ belong to the same ball,
    \[
        \max_{j<K}\|W_j-V_j\|_{X^{s_c}} \le\tfrac12\max_{j<K}\|W_j-V_j\|_{X^{s_c}} +C_K\delta^M,
    \]
    which gives the estimate for $e_0=W_0-V_0$ in \eqref{eq:jets-prepared-data}.

    It remains to estimate $V_0$ in $X^{s_c+K}$. More generally, for $0\le a\le K$,
    \begin{equation}\label{eq:jets-layered-regularity}
        V_j\in X^{s_c+a},\qquad \|V_j\|_{X^{s_c+a}}\le C_{K,a}\delta, \qquad 0\le j\le K-a.
    \end{equation}
    For $a=0$, this follows from the bound for the fixed point and the assumption on $V_K=W_K$. Suppose that \eqref{eq:jets-layered-regularity} holds for some $a<K$. For $0\le j\le K-a-1$, all the vectors $V_0,\ldots,V_j,V_{j+1}$ belong to $X^{s_c+a}$ with norms bounded by $C_{K,a}\delta$. By \eqref{eq:jets-Qj-size}, $Q_j(V_0,\ldots,V_j)$ is $O_{K,a}(\delta^3)$ in the same space. Hence \eqref{eq:jets-exact-equations} and \eqref{eq:jets-inverse-linear} give
    \[
        V_j=L^{-1}\bigl(V_{j+1}-Q_j(V_0,\ldots,V_j)\bigr) \in X^{s_c+a+1}, \qquad \|V_j\|_{X^{s_c+a+1}}\le C_{K,a+1}\delta.
    \]
    Since the induction has only $K$ steps, $\delta_0$ can be chosen so that $C_{K,a}\delta\le1$ at each step. Taking $a=K$ proves \eqref{eq:jets-prepared-data}. Throughout the induction, only $W_K\in X^{s_c}$ is needed.
\end{proof}

\subsection{Application to the transformed equation}

Consider the equation
\begin{equation}\label{eq:jets-normalized-evolution}
    w_t=Lw+Q(w)+R(w),
\end{equation}
where $Q$ satisfies the assumptions of the preceding subsection and $R$ is smooth near zero in $X^{s_c}$. Suppose that
\begin{equation}\label{eq:jets-remainder-order}
    D^aR(0)=0\qquad(0\le a<M).
\end{equation}
The errors $F_j$ in \eqref{eq:jets-approximate-equations} will be the time derivatives of $R(w(t))$ at $t=0$. The following estimate requires no mapping property of $R$ on $X^{s_c+K}$.

\begin{lemma}\label{lem:jets-differentiated-remainder}
    If $w$ is of class $C^K$ in time with values in $X^{s_c}$ near $t=0$ and
    \[
        \max_{0\le j\le K}\|w^{(j)}(0)\|_{X^{s_c}}\le C_0\delta,
    \]
    then, for sufficiently small $\delta>0$,
    \begin{equation}\label{eq:jets-remainder-jets}
        \left\|\left.\partial_t^jR(w(t))\right|_{t=0}\right\|_{X^{s_c}} \le C_{K,M}\delta^M,\qquad 0\le j\le K.
    \end{equation}
\end{lemma}
\begin{proof}
    By \eqref{eq:jets-remainder-order} and Taylor's formula,
    \[
        \|D^aR(w(0))\| \le C\delta^{M-a}\quad(a<M), \qquad \|D^aR(w(0))\|\le C\quad(M\le a\le K).
    \]
    This gives \eqref{eq:jets-remainder-jets} for $j=0$. For $1\le j\le K$, each term in the chain rule has the form
    \[
        c\,D^aR(w(0)) [w^{(b_1)}(0),\ldots,w^{(b_a)}(0)], \qquad b_\ell\ge1,\quad b_1+\cdots+b_a=j.
    \]
    Each of the $a$ time derivatives of $w$ is $O(\delta)$ in $X^{s_c}$. Thus the term is bounded by $C\delta^{M-a}\delta^a=C\delta^M$ for $a<M$ and by $C\delta^a\le C\delta^M$ for $a\ge M$.
\end{proof}

Consider a mild solution $w$ of \eqref{eq:jets-normalized-evolution} satisfying the assumptions of Lemma~\ref{lem:jets-differentiated-remainder}. For $0\le j<K$, differentiation of the translated mild identity gives the mild equation for $w^{(j)}$ with nonlinear term $\partial_t^j(Q(w)+R(w))$. As in the converse part of Lemma~\ref{lem:jet-domain}, taking the difference quotient at zero gives $w^{(j)}(0)\in\Dom(L;X^{s_c})$ and
\[
    Lw^{(j)}(0)=w^{(j+1)}(0) -Q_j(w(0),\ldots,w^{(j)}(0)) -\left.\partial_t^jR(w(t))\right|_{t=0}.
\]
Set $W_j=w^{(j)}(0)$ and $F_j=\left.\partial_t^jR(w(t))\right|_{t=0}$. By \eqref{eq:jets-remainder-jets}, \eqref{eq:jets-approximate-equations} holds after increasing $C_0$ if necessary. Lemma~\ref{lem:finite-jet-preparation} therefore gives $w(0)=V_0+e_0$ with the bounds in \eqref{eq:jets-prepared-data}.

\section{Preparation of time jets along a solution}\label{sec:dyn-preparation}

In the proof of Lemma~\ref{lem:finite-jet-preparation}, the last jet determines the remaining components of the small solution of \eqref{eq:jets-exact-equations}. For a solution $w$ of \eqref{eq:jets-normalized-evolution}, the same construction can be applied at each time $t$, with $\partial_t^Jw(t)$ as the last jet. The first step is to establish smooth dependence on this jet, so that the resulting recursion can be differentiated in time.

Throughout this section, $Q_j$ is defined by \eqref{eq:jets-Qj-definition}. The restrictions of the polynomial maps to the different spectral spaces agree on their common domains. Each result involves only finitely many of these spaces. As in Section~\ref{sec:time-jet-preparation}, the remainder $R$ is assumed to be smooth only in $X^{s_c}$.

\subsection{Smooth dependence on the last jet}

\begin{lemma}\label{lem:dyn-terminal-map}
    Fix an integer $J\ge0$. Suppose that $Q$ is a continuous polynomial vector field on each $X^{s_c+a}$, $0\le a\le J$, vanishing to order at least three at the origin. Set
    \[
        \mathcal Y_J=\prod_{j=0}^J X^{s_c+J-j},\qquad \norm{V}_{\mathcal Y_J} =\max_{0\le j\le J}\norm{V_j}_{X^{s_c+J-j}}.
    \]
    There exist positive constants $\rho_J,\eta_J,C_J$ and a $C^\infty$ map
    \[
        P_J:B_{X^{s_c}}(\rho_J)\longrightarrow\mathcal Y_J, \qquad P_J(\zeta)=(P_{J,0}(\zeta),\ldots,P_{J,J}(\zeta)),
    \]
    where the spaces are regarded as real Banach spaces. For every $\zeta\in B_{X^{s_c}}(\rho_J)$, $V=P_J(\zeta)$ satisfies
    \begin{equation}\label{eq:dyn-terminal-recursion}
        V_J=\zeta,\qquad LV_j=V_{j+1}-Q_j(V_0,\ldots,V_j),\quad 0\le j<J.
    \end{equation}
    For $J\ge1$, the radius $\rho_J$ can be chosen so that $\max_{j<J}\norm{V_j}_{X^{s_c}}<\eta_J$, and $V$ is the unique solution of \eqref{eq:dyn-terminal-recursion} satisfying this bound. Moreover,
    \begin{align}
        \norm{P_J(\zeta)}_{\mathcal Y_J} &\le C_J\norm{\zeta}_{X^{s_c}}, \label{eq:dyn-terminal-size}\\
        \norm{P_J(\zeta)-P_J(\widetilde\zeta)}_{\mathcal Y_J} &\le C_J\norm{\zeta-\widetilde\zeta}_{X^{s_c}} \quad(\norm{\zeta}_{X^{s_c}},\norm{\widetilde\zeta}_{X^{s_c}}<\rho_J). \label{eq:dyn-terminal-lipschitz}
    \end{align}
    The constants depend only on $J,Q,L,s_c$ and the polynomial bounds on the spaces $X^{s_c+a}$, $0\le a\le J$. For $J=0$, $P_{0,0}(\zeta)=\zeta$.
\end{lemma}
\begin{proof}
    The assertion is immediate for $J=0$. Suppose that $J\ge1$. Equip $(X^{s_c})^J$ with the maximum norm. As in the proof of Lemma~\ref{lem:finite-jet-preparation}, define
    \begin{equation}\label{eq:dyn-parameter-contraction}
        (T_\zeta V)_j =L^{-(J-j)}\zeta -\sum_{\ell=j}^{J-1}L^{-(\ell-j+1)} Q_\ell(V_0,\ldots,V_\ell),\qquad 0\le j<J.
    \end{equation}
    For a tuple $V=(V_0,\ldots,V_J)$, evaluation of $T_\zeta$ or its derivatives at $V$ always means evaluation at $(V_0,\ldots,V_{J-1})$.

    Since each $Q_\ell$ vanishes to order at least three, there exists $\eta_J>0$ independent of $\zeta$ such that on the closed ball of radius $\eta_J$ the norm of $D_VT_\zeta$ is at most $1/2$ and the sum in \eqref{eq:dyn-parameter-contraction} has norm at most $\eta_J/4$. Choose $\rho_J>0$ so that the linear term has norm at most $\eta_J/4$ for $\norm{\zeta}_{X^{s_c}}<\rho_J$. The contraction mapping theorem gives a unique fixed point in the closed ball of radius $\eta_J$. Its norm is at most $\eta_J/2$.

    Each term in \eqref{eq:dyn-parameter-contraction} contains a factor $L^{-1}$. Hence $V_j\in\Dom(L;X^{s_c})$ for $j<J$. Applying $L$ to the formula for $V_j$ and comparing it with that for $V_{j+1}$ gives \eqref{eq:dyn-terminal-recursion}, with $V_J=\zeta$. Conversely, repeated substitution of $L^{-1}$ in \eqref{eq:dyn-terminal-recursion} gives the fixed point equation. This proves uniqueness.

    First consider the dependence of the fixed point on $\zeta$ in $(X^{s_c})^J$. Comparing the equations for two values of $\zeta$ and using the contraction estimate gives Lipschitz continuity. Moreover, the inverse of $I-D_VT_\zeta(P_J(\zeta))$ has norm at most two. Thus the Fr\'echet derivative of the fixed point in the direction $h\in X^{s_c}$ is the unique solution $Y$ of
    \[
        \bigl(I-D_VT_\zeta(P_J(\zeta))\bigr)Y =D_\zeta T_\zeta(P_J(\zeta))h.
    \]
    Indeed, the difference of the fixed points corresponding to $\zeta+h$ and $\zeta$ is $O(\norm h_{X^{s_c}})$. Taylor's formula in the fixed point equation therefore gives a quadratic remainder, which is still $o(\norm h_{X^{s_c}})$ after applying the above inverse. The same operator acts on the highest derivative at each subsequent differentiation. Since the coefficients are polynomial in the components of the fixed point and the remaining terms involve only lower derivatives, induction gives smooth dependence on $\zeta$.

    Including the last component $P_{J,J}(\zeta)=\zeta$ gives $P_J\in C^\infty(B_{X^{s_c}}(\rho_J);(X^{s_c})^{J+1})$. The first derivative is uniformly bounded on this ball. Since $P_J(0)=0$, it follows that $\max_j\norm{P_{J,j}(\zeta)}_{X^{s_c}}\le C_J\norm\zeta_{X^{s_c}}$.

    It remains to prove smoothness with values in $\mathcal Y_J$. For $0\le a\le J$, the maps $P_{J,j}$, $j\le J-a$, are smooth from $B_{X^{s_c}}(\rho_J)$ to $X^{s_c+a}$. The case $a=0$ has just been proved. Suppose the assertion holds for some $a<J$. For $j\le J-a-1$, both terms inside the parentheses in
    \begin{equation}\label{eq:dyn-smooth-layer}
        P_{J,j}(\zeta)=L^{-1}\left( P_{J,j+1}(\zeta) -Q_j(P_{J,0}(\zeta),\ldots,P_{J,j}(\zeta))\right)
    \end{equation}
    are smooth with values in $X^{s_c+a}$ by the induction hypothesis. The boundedness of $L^{-1}:X^{s_c+a}\to X^{s_c+a+1}$ proves the assertion for $a+1$.

    Applying \eqref{eq:jets-Qj-size} at each step of \eqref{eq:dyn-smooth-layer} also gives
    \[
        \norm{P_{J,j}(\zeta)}_{X^{s_c+a+1}} \le C\norm{\zeta}_{X^{s_c}}, \qquad 0\le j\le J-a-1.
    \]
    Since the induction is finite, $\rho_J$ can be chosen so that all these norms are at most one. To bound the first derivatives, differentiate \eqref{eq:dyn-smooth-layer} in the direction $h$. This gives
    \[
        \begin{aligned}
            DP_{J,j}(\zeta)h &=L^{-1}\biggl(DP_{J,j+1}(\zeta)h\\
            &\qquad-\sum_{a'=0}^j \partial_{a'}Q_j(P_{J,0}(\zeta),\ldots,P_{J,j}(\zeta)) DP_{J,a'}(\zeta)h\biggr).
        \end{aligned}
    \]
    Here $\partial_{a'}Q_j$ denotes the derivative with respect to $V_{a'}$. Each of these derivatives is bounded on bounded sets of $(X^{s_c+a})^{j+1}$. Thus the uniform bounds for the first derivatives with values in $X^{s_c+a}$ give the corresponding bounds in $X^{s_c+a+1}$ for $j\le J-a-1$. Integrating $DP_J$ along the segment joining $\zeta$ and $\widetilde\zeta$ proves \eqref{eq:dyn-terminal-lipschitz}. Taking $\widetilde\zeta=0$ gives \eqref{eq:dyn-terminal-size}.
\end{proof}

\subsection{Equation for the prepared variable}

For $V(t)=P_J(\partial_t^Jw(t))$, the recursion \eqref{eq:dyn-terminal-recursion} gives $V_1=LV_0+Q(V_0)$ for $J\ge1$. In general, $\partial_tV_0$ need not coincide with $V_1$. The following proposition estimates their difference in $X^{s_c+J}$ using only bounds for $w$ and its first $J$ time derivatives in $X^{s_c}$.

\begin{proposition}\label{prop:dyn-preparation}
    Fix integers $J\ge0$, $M\ge3$ and a constant $C_0>0$. Suppose that $Q$ satisfies the assumptions of Lemma~\ref{lem:dyn-terminal-map} and that $R$ is smooth on a ball about the origin in $X^{s_c}$, with $D^aR(0)=0$ for $0\le a<M$. Only bounds for the derivatives of $R$ through order $\max(M,J)$ on a sufficiently small fixed ball in $X^{s_c}$ are required. The radius of this ball may depend on $M,J$.

    Let $w\in C^{J+1}(I;X^{s_c})$ be a mild solution of \eqref{eq:jets-normalized-evolution} on an interval $I$. Set $W_j=\partial_t^j w$ and suppose that
    \begin{equation}\label{eq:dyn-jet-bootstrap}
        \sup_{t\in I}\max_{0\le j\le J}\norm{W_j(t)}_{X^{s_c}} \le C_0\delta.
    \end{equation}
    There exist constants $\delta_0,C>0$ such that for $0<\delta\le\delta_0$, the functions $V(t)=P_J(W_J(t))$ and $v(t)=V_0(t)$ are well defined on $I$ and satisfy, uniformly for $t\in I$,
    \begin{align}
        \max_{0\le j\le J}\norm{V_j(t)}_{X^{s_c+J-j}} &\le C\delta, \label{eq:dyn-prepared-size}\\
        \max_{0\le j\le J}\norm{W_j(t)-V_j(t)}_{X^{s_c}} &\le C\delta^M. \label{eq:dyn-prepared-closeness}
    \end{align}
    Moreover, there exists $E_0\in C(I;X^{s_c+J})$ such that
    \begin{equation}\label{eq:dyn-prepared-evolution}
        v_t=Lv+Q(v)+E_0(t),\qquad \sup_{t\in I}\norm{E_0(t)}_{X^{s_c+J}}\le C\delta^M.
    \end{equation}
    The equation holds in the strong sense in $X^{s_c+J-1}$ and in the mild sense in $X^{s_c+J}$. In particular, $v\in C(I;X^{s_c+J})\cap C^1(I;X^{s_c+J-1})$. For $J=0$, $v=w$ and $E_0=R(w)$.

    The constants $C,\delta_0$ may depend on $J,M,C_0,Q,L,s_c$ and the above bounds for the derivatives of $R$ in $X^{s_c}$. They are independent of $\delta$, the length of $I$ and the size of $W_{J+1}$ on $I$. No estimate for $R(w)$ in a higher spectral space is required.
\end{proposition}
\begin{proof}
    For $0\le j\le J$, set $R_j(W)=\partial_t^jR(w)$. For $J\ge1$, we apply Lemma~\ref{lem:jets-differentiated-remainder} with $K=J$ to the curve $\tau\mapsto w(t+\tau)$ at $\tau=0$ for each interior point $t$ of $I$. By \eqref{eq:dyn-jet-bootstrap} and continuity at any included endpoints, we obtain
    \begin{equation}\label{eq:dyn-remainder-jets}
        \norm{R_j(W)}_{X^{s_c}}\le C\delta^M,\qquad 0\le j\le J,
    \end{equation}
    uniformly on $I$. For $J=0$, the same estimate follows directly from Taylor's formula.

    Since $w\in C^{J+1}(I;X^{s_c})$, Lemma~\ref{lem:jet-domain} applied to \eqref{eq:jets-normalized-evolution} gives
    \begin{equation}\label{eq:dyn-actual-domain}
        W_j\in C(I;\Dom(L;X^{s_c})),\qquad LW_j=W_{j+1}-Q_j(W)-R_j(W),\quad 0\le j\le J,
    \end{equation}
    where $\Dom(L;X^{s_c})$ is endowed with the graph norm. Indeed, $W_{j+1}$, $Q_j(W)$ and $R_j(W)$ are continuous in $X^{s_c}$ for every $j\le J$. For $j=J$, this argument uses the existence of $W_{J+1}$ without requiring any bound on its norm.

    For $J=0$, the conclusion follows from \eqref{eq:jets-normalized-evolution}, \eqref{eq:dyn-remainder-jets} and \eqref{eq:dyn-actual-domain} with $v=w$ and $E_0=R(w)$. Suppose now that $J\ge1$.

    Choose $\delta_0$ sufficiently small that $\norm{W_J}_{X^{s_c}}<\rho_J$ and $\max_{j<J}\norm{W_j}_{X^{s_c}}<\eta_J$ throughout $I$. Combining \eqref{eq:dyn-terminal-size} with \eqref{eq:dyn-jet-bootstrap} gives \eqref{eq:dyn-prepared-size}. To compare $W$ and $V$, apply $L^{-1}$ successively in \eqref{eq:dyn-actual-domain} and \eqref{eq:dyn-terminal-recursion}. Since $V_J=W_J$, this gives
    \[
        W_j=(T_{W_J}W)_j -\sum_{\ell=j}^{J-1}L^{-(\ell-j+1)}R_\ell(W), \qquad V_j=(T_{W_J}V)_j,\quad j<J.
    \]
    The first $J$ components of $W$ and $V$ lie in the ball on which $T_{W_J}$ is a contraction. Subtracting the two identities and using \eqref{eq:dyn-remainder-jets} proves \eqref{eq:dyn-prepared-closeness}. Only negative powers of $L$ act on the terms $R_\ell(W)$.

    To derive the equation for $v$, first note that $W_J\in C^1(I;X^{s_c})$. By the smoothness of $P_J$, $V_j\in C^1(I;X^{s_c+J-j})$ for $0\le j\le J$. For $j<J$, \eqref{eq:dyn-terminal-recursion} also gives $LV_j\in C^1(I;X^{s_c})$. Applying the closedness of $L$ to the difference quotients of $V_j$ yields $\partial_tV_j\in\Dom(L;X^{s_c})$ and $L\partial_tV_j=\partial_t(LV_j)$. Moreover, $V_J=W_J\in\Dom(L;X^{s_c})$ by \eqref{eq:dyn-actual-domain}.

    Define
    \begin{equation}\label{eq:dyn-error-definition}
        V_{J+1}:=LV_J+Q_J(V_0,\ldots,V_J),\qquad E_j:=\partial_tV_j-V_{j+1},\quad 0\le j\le J.
    \end{equation}
    Thus $V_{J+1}$ and $E_j$, $0\le j\le J$, belong to $X^{s_c}$, and $E_j\in\Dom(L;X^{s_c})$ for $j<J$. Since $\partial_tV_J=W_{J+1}$ and $LV_J=LW_J$, substitution of \eqref{eq:dyn-actual-domain} for $j=J$ cancels $W_{J+1}$ and gives
    \begin{equation}\label{eq:dyn-terminal-cancellation}
        E_J=R_J(W)+Q_J(W_0,\ldots,W_J)-Q_J(V_0,\ldots,V_J).
    \end{equation}
    All terms on the right are continuous in $X^{s_c}$. By \eqref{eq:dyn-remainder-jets}, \eqref{eq:dyn-prepared-closeness} and the Lipschitz estimate \eqref{eq:jets-Qj-lip}, $\norm{E_J}_{X^{s_c}}\le C\delta^M$.

    For $j<J$, the recursion for $E_j$ follows from the identity
    \[
        Q_{j+1}(V_0,\ldots,V_{j+1}) =\sum_{a=0}^j\partial_aQ_j(V_0,\ldots,V_j)V_{a+1}
    \]
    obtained by the chain rule in \eqref{eq:jets-Qj-definition}. Indeed, differentiating \eqref{eq:dyn-terminal-recursion} in time and subtracting the equation for $LV_{j+1}$ gives
    \begin{equation}\label{eq:dyn-linearized-recursion}
        LE_j=E_{j+1}-\sum_{a=0}^j\partial_aQ_j(V_0,\ldots,V_j)E_a, \qquad 0\le j<J.
    \end{equation}
    For $j=J-1$, the equation for $LV_J$ follows from the definition of $V_{J+1}$ in \eqref{eq:dyn-error-definition}.

    First consider \eqref{eq:dyn-linearized-recursion} in $X^{s_c}$. Repeated application of $L^{-1}$ gives
    \begin{equation}\label{eq:dyn-linearized-inverse}
        E_j=L^{-(J-j)}E_J- \sum_{\ell=j}^{J-1}L^{-(\ell-j+1)} \sum_{a=0}^{\ell}\partial_aQ_\ell(V_0,\ldots,V_\ell)E_a, \quad j<J.
    \end{equation}
    Since the polynomials $Q_\ell$ vanish to order at least three, \eqref{eq:dyn-prepared-size} implies that the sum defines a linear operator on $(X^{s_c})^J$ of norm at most $C\delta^2$. Decreasing $\delta_0$ makes this norm at most $1/2$. Thus the operator obtained by moving the sum in \eqref{eq:dyn-linearized-inverse} to the left has an inverse of norm at most two. The estimate for $E_J$ then gives $\max_{j\le J}\norm{E_j}_{X^{s_c}}\le C\delta^M$.

    To obtain the estimates in the higher spectral spaces, it suffices to prove by induction that, for $0\le a\le J$,
    \[
        E_j\in C(I;X^{s_c+a}),\qquad \sup_I\norm{E_j}_{X^{s_c+a}}\le C_a\delta^M, \quad j\le J-a.
    \]
    For $a=0$, the estimate has just been proved and continuity follows from \eqref{eq:dyn-error-definition} and \eqref{eq:dyn-terminal-cancellation}. Suppose that the assertion holds for some $a<J$. For $j\le J-a-1$, $E_{j+1}$ and all $E_b$, $b\le j$, belong to $C(I;X^{s_c+a})$. By \eqref{eq:dyn-prepared-size} and the continuous embeddings of the spectral spaces, $V_b\in C(I;X^{s_c+a})$ for $b\le j$, with norms bounded by $C\delta$ uniformly on $I$. Consequently, the sum in \eqref{eq:dyn-linearized-recursion} is continuous in $X^{s_c+a}$ and has norm $O(\delta^2\delta^M)$. Applying $L^{-1}:X^{s_c+a}\to X^{s_c+a+1}$ gives the assertion for $a+1$, with bound $C_{a+1}\delta^M$. Taking $a=J-j$ for each $j$ yields
    \begin{equation}\label{eq:dyn-full-forcing-tower}
        E_j\in C(I;X^{s_c+J-j}),\qquad \sup_I\norm{E_j}_{X^{s_c+J-j}}\le C\delta^M, \quad 0\le j\le J.
    \end{equation}
    In particular, $\partial_tV_0=V_1+E_0=LV_0+Q(V_0)+E_0$, which proves \eqref{eq:dyn-prepared-evolution}.

    Set $s_*=s_c+J$. The smoothness of $P_J$ gives $v\in C^1(I;X^{s_*})$, although no uniform bound for $\partial_t v$ in this space is needed. Thus the equation holds in the strong sense in $X^{s_*-1}$. Since $Q(v)+E_0\in C(I;X^{s_*})$, for $t_0,t\in I$ the expression
    \[
        e^{(t-t_0)L}v(t_0) +\int_{t_0}^t e^{(t-\tau)L}\bigl(Q(v(\tau))+E_0(\tau)\bigr)\,d\tau
    \]
    is well defined in $X^{s_*}$. By the variation of constants formula in $X^{s_*-1}$, it coincides with $v(t)$ in that space. The injectivity of the embedding $X^{s_*}\hookrightarrow X^{s_*-1}$ proves the mild identity in $X^{s_*}$.
\end{proof}

\subsection{Decomposition of the prepared initial datum}

Proposition~\ref{prop:dyn-preparation} gives an estimate for $v(t)$ in $X^{s_c+J}$ as long as \eqref{eq:dyn-jet-bootstrap} holds. To apply Proposition~\ref{prop:forced-prepared-stability}, a decomposition of $v(0)$ into a more regular term and a small error in $X^{s_c+J}$ is also needed. The following lemma gives this decomposition by comparing the preparations of orders $J$ and $J+K$ at the initial time.

\begin{lemma}\label{lem:dyn-short-long}
    Fix integers $J\ge0$, $K\ge1$, $M\ge3$ and a constant $C_0>0$. Suppose that $Q$ is a continuous polynomial on each $X^{s_c+a}$, $0\le a\le J+K$, vanishing to order at least three at the origin. Let $W_0,\ldots,W_{J+K}$ satisfy
    \[
        W_j\in \Dom(L;X^{s_c})\ (j<J+K),\qquad W_{J+K}\in X^{s_c},
    \]
    and
    \begin{equation}\label{eq:dyn-two-initial-sizes}
        \max_{j\le J}\norm{W_j}_{X^{s_c}}\le C_0\varepsilon, \qquad \max_{j\le J+K}\norm{W_j}_{X^{s_c}}\le C_0\delta_{\rm hi}.
    \end{equation}
    Suppose also that for $0\le j<J+K$,
    \[
        LW_j=W_{j+1}-Q_j(W_0,\ldots,W_j)-F_j, \qquad \max_{j<J+K}\norm{F_j}_{X^{s_c}}\le C_0\delta_{\rm hi}^M.
    \]
    For sufficiently small $\delta_{\rm hi}>0$, set $v_0=P_{J,0}(W_J)$ and $s_*=s_c+J$. Then there exist $u_0\in X^{s_*+K}$ and $e_0\in X^{s_*}$ such that
    \begin{align}
        v_0&=u_0+e_0,\qquad \norm{u_0}_{X^{s_*+K}}\le C\delta_{\rm hi}, \label{eq:dyn-initial-good-high}\\
        \norm{e_0}_{X^{s_*}}&\le C\delta_{\rm hi}^M, \qquad \norm{u_0}_{X^{s_*}}\le C(\varepsilon+\delta_{\rm hi}^M). \label{eq:dyn-initial-bad-small}
    \end{align}
    The constants depend on $J,K,M,C_0,Q,L,s_c$ and are independent of $\varepsilon$ and $\delta_{\rm hi}$. In particular, for $\delta_{\rm hi}=C_B\sqrt\varepsilon$ with $C_B$ fixed, $u_0$ is $O(\sqrt\varepsilon)$ in $X^{s_*+K}$ and $O(\varepsilon)$ in $X^{s_*}$, while $e_0$ is $O(\varepsilon^{M/2})$ in $X^{s_*}$.
\end{lemma}
\begin{proof}
    Set $U=P_{J+K}(W_{J+K})$. By Lemma~\ref{lem:dyn-terminal-map} and \eqref{eq:dyn-two-initial-sizes},
    \[
        \norm{U_0}_{X^{s_c+J+K}}\le C\delta_{\rm hi}, \qquad \max_{j\le J+K}\norm{U_j}_{X^{s_c}}\le C\delta_{\rm hi}.
    \]
    As in the proof of Lemma~\ref{lem:finite-jet-preparation}, comparing the recursions for $W$ and $U$ gives
    \begin{equation}\label{eq:dyn-long-initial-error}
        \max_{j\le J+K}\norm{W_j-U_j}_{X^{s_c}} \le C\delta_{\rm hi}^M.
    \end{equation}
    Indeed, applying $L^{-1}$ successively to the equations for $W_j$ expresses $(T_{W_{J+K}}W)_j-W_j$, $j<J+K$, as a sum of negative powers of $L$ applied to the $F_j$. Each sum is $O(\delta_{\rm hi}^M)$ in $X^{s_c}$. For sufficiently small $\delta_{\rm hi}$, the first $J+K$ components of $W$ and $U$ lie in the ball on which $T_{W_{J+K}}$ is a contraction. Since $U_{J+K}=W_{J+K}$, the contraction estimate and the fixed point equation for $U$ give \eqref{eq:dyn-long-initial-error}.

    The first $J+1$ components of $U$ satisfy \eqref{eq:dyn-terminal-recursion} with $\zeta=U_J$. For $J\ge1$, the threshold for $\delta_{\rm hi}$ can be decreased so that $\norm{U_J}_{X^{s_c}}<\rho_J$ and $\max_{j<J}\norm{U_j}_{X^{s_c}}<\eta_J$. By uniqueness in Lemma~\ref{lem:dyn-terminal-map},
    \[
        (U_0,\ldots,U_J)=P_J(U_J).
    \]
    For $J=0$, this identity follows from $P_{0,0}(U_0)=U_0$. The Lipschitz estimate \eqref{eq:dyn-terminal-lipschitz} and \eqref{eq:dyn-long-initial-error} now give
    \[
        \norm{v_0-U_0}_{X^{s_c+J}} =\norm{P_{J,0}(W_J)-P_{J,0}(U_J)}_{X^{s_c+J}} \le C\norm{W_J-U_J}_{X^{s_c}} \le C\delta_{\rm hi}^M.
    \]
    Moreover, \eqref{eq:dyn-two-initial-sizes} and \eqref{eq:dyn-long-initial-error} imply $\norm{U_J}_{X^{s_c}}\le C_0\varepsilon+C\delta_{\rm hi}^M$. Applying \eqref{eq:dyn-terminal-size} to $P_J(U_J)$ yields $\norm{U_0}_{X^{s_c+J}}\le C(\varepsilon+\delta_{\rm hi}^M)$. Thus $u_0=U_0$ and $e_0=v_0-U_0$ satisfy \eqref{eq:dyn-initial-good-high} and \eqref{eq:dyn-initial-bad-small}. For $\delta_{\rm hi}=C_B\sqrt\varepsilon$, the last assertion follows from $M\ge3$ and $\delta_{\rm hi}^M=O(\varepsilon^{M/2})=o(\varepsilon)$.
\end{proof}

In the proof of Theorem~\ref{thm:abstract}, the derivatives of orders $J+1,\ldots,J+K$ enter the above decomposition only at $t=0$, where a bound of order $\sqrt\varepsilon$ suffices. On the whole interval $I$, the estimate for $E_0$ in \eqref{eq:dyn-prepared-evolution} uses only the bounds of order $\varepsilon$ for the time derivatives through order $J$. Thus $E_0$ is of order $\varepsilon^M$ in $X^{s_c+J}$. In the next section, the Hamiltonian normal form is applied to $Lv+Q(v)$, with $E_0$ treated as an external forcing. This argument does not require $P_J$ to be symplectic.

\section{Stability of the prepared equation with continuous forcing}\label{sec:forced-prepared-stability}

Proposition~\ref{prop:dyn-preparation} gives an equation for $v$ with a continuous forcing in $X^{s_c+J}$, and Lemma~\ref{lem:dyn-short-long} gives a decomposition of $v(0)$. The normal form and energy estimates of \cite{BBGI} will be used to bound $v(t)$ in $X^s$ for any fixed $s\ge\nu+2$. In the application to Theorem~\ref{thm:abstract}, $s=s_c+J$. The forcing need not be Hamiltonian.

Throughout this section, $\|\cdot\|_\sigma$ denotes the packet norm on $X^\sigma$ introduced in Section~\ref{sec:abstract},
\begin{equation}\label{eq:forced-packet-norm}
    \|z\|_{\sigma}^2 :=\sum_{k\ge1}k^{2\sigma}\|\Pi_kz\|_{\mathcal H}^2.
\end{equation}
Thus $\|\cdot\|_0=\|\cdot\|_{\mathcal H}$. If the positive and negative signs in each monomial of a Hamiltonian $P$ balance in every packet, then $\{\|\Pi_k z\|_{\mathcal H}^2,P\}=0$ for every $k$. For this reason, all energy identities below are written in terms of \eqref{eq:forced-packet-norm}. The equivalence of the two norms on $X^\sigma$ is used only in estimates.

In \cite{BBGI}, the gradient is defined by $\nabla P=2\partial_{\bar z}P$ and the quadratic Hamiltonian is $\frac12\sum_j\omega_j|z_j|^2$. Hence $P/2$ in the notation of \cite{BBGI} generates the same vector field as $P$ in Section~\ref{sec:abstract}. The constants below absorb this factor of two.

\begin{proposition}\label{prop:forced-prepared-stability}
    Suppose that Assumption~\ref{ass:spectral} holds ($\alpha=1$ in the notation of \cite{BBGI}). Fix $\nu\ge1$ and $s\ge\nu+2$. For an integer $r\ge32$, set
    \[
        d_r:=2a_r+r\beta+2,
    \]
    and choose integers
    \begin{equation}\label{eq:forced-integer-choices}
        K>9r^2(d_r+1),\qquad M\ge16r+4.
    \end{equation}
    Consider
    \[
        \mathcal Q=\sum_{q=4}^M\mathcal Q_q,\qquad Q=X_{\mathcal Q},
    \]
    where each $\mathcal Q_q$ is a real homogeneous Hamiltonian of degree $q$ in the class $\mathscr H_q^{\nu,n}$ of \cite[Definition~5.13]{BBGI} for every finite $n$. These classes are defined by coefficient estimates of the form \eqref{eq:temporal-all-localization} with $\nu$ in place of $b$. The exponent $\nu$ is independent of $q$ and $n$.

    For every $C_{\rm in},C_{\rm hi},C_{\rm err}\ge1$, there exists $\varepsilon_0>0$ with the following property. Let $I$ be an interval containing zero. For $0<\varepsilon<\varepsilon_0$, consider a mild solution $v\in C(I;X^s)$ of
    \begin{equation}\label{eq:forced-polynomial-evolution}
        v_t=Lv+Q(v)+F(t),\qquad F\in C(I;X^s),\qquad \sup_{t\in I}\|F(t)\|_s\le\varepsilon^r.
    \end{equation}
    Suppose that the initial datum admits the decomposition
    \begin{equation}\label{eq:forced-prepared-data}
        v(0)=b_0+e_0,\qquad \|v(0)\|_s\le C_{\rm in}\varepsilon,\quad \|b_0\|_{s+K}\le C_{\rm hi}\sqrt\varepsilon,\quad \|e_0\|_s\le C_{\rm err}\varepsilon^{M/2}.
    \end{equation}
    Set $T_\varepsilon:=\varepsilon^{-r/(18s)}$ and
    \[
        I_\varepsilon:=I\cap[-T_\varepsilon,T_\varepsilon].
    \]
    Then, for every $t\in I_\varepsilon$,
    \begin{equation}\label{eq:forced-stability-conclusion}
        \|v(t)\|_s\le 2(C_{\rm in}+1)\varepsilon.
    \end{equation}
    If the forcing in \eqref{eq:forced-polynomial-evolution} is given on $[-T_\varepsilon,T_\varepsilon]$, the local solution extends to the whole interval. If $F$ is given only on $I$, the estimate on $I_\varepsilon$ requires no extension of $F$.

    The integers $r,K,M$ can be chosen independently of $C_{\rm hi}$ and $C_{\rm err}$. The constant $\varepsilon_0$ may depend on the three constants in \eqref{eq:forced-prepared-data}, the polynomial $\mathcal Q$, $s,r,M,K$, and the spectral data. The constant $2(C_{\rm in}+1)$ in \eqref{eq:forced-stability-conclusion} is independent of $C_{\rm hi}$, $C_{\rm err}$ and any constant used to obtain the bound on $F$ in \eqref{eq:forced-polynomial-evolution}.
\end{proposition}
\begin{proof}
    \textbf{The normal form.}\quad Fix an integer $n\ge s+K+2$ and set
    \begin{equation}\label{eq:forced-frequency-choices}
        N:=\left\lceil\varepsilon^{-8r/K}\right\rceil, \qquad \gamma:=N^{-d_r}.
    \end{equation}
    By \eqref{eq:forced-integer-choices}, $8r^2d_r/K<8/9$. Since $N\le 2\varepsilon^{-8r/K}$ for $\varepsilon\le1$, it follows, for $\varepsilon_0$ sufficiently small, that
    \begin{equation}\label{eq:forced-gamma-bounds}
        \gamma^{-r}\le\varepsilon^{-8/9},\qquad \varepsilon\ll\gamma, \qquad \sqrt\varepsilon\ll\gamma.
    \end{equation}
    Only the terms of degree at most $r$ in the Hamiltonian enter the normal form. Thus $a_q\le a_r$ for all the degrees involved, which accounts for the choice of $a_r$ in $d_r$.

    Set $\mathcal P=\sum_{q=4}^r\mathcal Q_q$. Since $\nu\ge\alpha=1$ and $n\ge\nu+1$, we apply \cite[Theorem~6.4]{BBGI} to the Hamiltonian $(H_0+\mathcal P)/2$ in the convention of \cite{BBGI}. If $\widetilde\chi$ is the generating Hamiltonian in that convention, the same flow is generated by $\chi=2\widetilde\chi$ in ours. Writing $z=\Psi(v)$ with $\Psi=\Phi_\chi^1$ and multiplying the normal form identity by two, we obtain
    \[
        (H_0+\mathcal P)\circ\Psi^{-1}=H_0+\mathcal Z+\mathcal R,
    \]
    where $\mathcal Z$ is a $\gamma$-resonant polynomial of degree at most $r$. Moreover,
    \begin{equation}\label{eq:forced-bbgi-estimates}
        \|\chi\|_{\mathscr I^{\nu,n}_\gamma}\le C\gamma^{-1},\qquad \|\mathcal Z\|_{\mathscr I^{\nu,n}_\gamma}\le C,\qquad \|X_{\mathcal R}(z)\|_s \le C\gamma^{-r+2}\|z\|_s^r.
    \end{equation}
    For some $c>0$, the last estimate holds for $\|z\|_s\le c\gamma$, and the transformation is defined on a ball of radius $c\gamma$ in $X^{1+\nu}$. By \cite[Lemma~5.22, equations~(35) to~(38)]{BBGI}, $\Psi$ and $\Psi^{-1}$ preserve $X^\sigma$ for $1+\nu\le\sigma\le n$ and satisfy
    \begin{align}
        \|\Psi^{\pm1}(y)-y\|_\sigma &\le C\gamma^{-1}\|y\|_{1+\nu}\|y\|_\sigma, \label{eq:forced-flow-tame}\\
        \|D\Psi^{\pm1}(y)-I\|_{X^s\to X^s} &\le C\gamma^{-1}\|y\|_s \left\langle C\gamma^{-1}\|y\|_s\right\rangle^{r-3}. \label{eq:forced-flow-differential}
    \end{align}
    The constants in these estimates may depend on the coefficient norms of the fixed polynomial, but are independent of $N,\gamma$ and $\varepsilon$.

    \textbf{High frequencies of the initial datum.}\quad By \eqref{eq:forced-prepared-data}, $\|b_0\|_s\le C_{\rm in}\varepsilon+ C_{\rm err}\varepsilon^{M/2}=O(\varepsilon)$. Only $b_0$ is assumed to belong to $X^{s+K}$. Applying \eqref{eq:forced-flow-tame} to $b_0$ with $\sigma=s+K$ and \eqref{eq:forced-flow-differential} in $X^s$ along the segment from $b_0$ to $b_0+e_0$ gives
    \begin{align}
        \|\Pi_{>N}z(0)\|_s &\le N^{-K}\|\Psi(b_0)\|_{s+K} +\|\Psi(b_0+e_0)-\Psi(b_0)\|_s\nonumber\\
        &\le C\sqrt\varepsilon N^{-K} +C\varepsilon^{M/2}\nonumber\\
        &\le C\varepsilon^{8r+1/2}+C\varepsilon^{M/2} =o(\varepsilon^{8r}).\label{eq:forced-initial-tail}
    \end{align}
    The last estimate follows from $N^{-K}\le\varepsilon^{8r}$ and $M/2\ge8r+2$. Applying \eqref{eq:forced-flow-tame} to $v(0)$ with $\sigma=s$ also gives $\|z(0)\|_s\le(C_{\rm in}+o(1))\varepsilon$.

    \textbf{The transformed equation.}\quad Set $D:=C_{\rm in}+1$. Consider a subinterval of $I_\varepsilon$ containing zero on which $\|v(t)\|_s\le4D\varepsilon$. By \eqref{eq:forced-gamma-bounds} and \eqref{eq:forced-flow-tame}, $\|z(t)\|_s\le5D\varepsilon$ for $\varepsilon_0$ sufficiently small. Denote by $Q_{>r}$ the sum of the vector fields of $\mathcal Q_{r+1},\ldots,\mathcal Q_M$. Since each of these fields vanishes to order at least $r$ at zero,
    \[
        \|Q_{>r}(v(t))\|_s\le C_D\varepsilon^r.
    \]
    The equation for $z$ therefore takes the form
    \begin{equation}\label{eq:forced-normalized-evolution}
        z_t=Lz+X_{\mathcal Z}(z)+X_{\mathcal R}(z)+f(t), \qquad f(t)=D\Psi(v(t))[Q_{>r}(v(t))+F(t)],
    \end{equation}
    where $\|f(t)\|_s\le C_D\varepsilon^r$ by \eqref{eq:forced-polynomial-evolution} and \eqref{eq:forced-flow-differential}. Only this bound on $f$ is needed in the energy estimates. Moreover, \eqref{eq:forced-bbgi-estimates} and \eqref{eq:forced-gamma-bounds} give $\|X_{\mathcal R}(z(t))\|_s\le C_D\varepsilon^{r-8/9}$. Thus, after decreasing $\varepsilon_0$ if necessary,
    \begin{equation}\label{eq:forced-total-error}
        \|X_{\mathcal R}(z(t))+f(t)\|_s \le \varepsilon^{r-1}.
    \end{equation}
    Pairing this sum in $X^s$ with a vector of norm $O_D(\varepsilon)$ gives a contribution of order $O_D(\varepsilon^r)$.

    \textbf{Energy estimates for the resonant terms.}\quad Set
    \[
        a(t):=\|\Pi_{>N}z(t)\|_s,\qquad b(t):=\|\Pi_{>N}z(t)\|_{\mathcal H},\qquad \ell(t):=\|\Pi_{\le N}z(t)\|_s^2.
    \]
    To apply \cite[Proposition~6.8]{BBGI} to these three quantities, it remains to check the resonance threshold, since the exponents $a_q$ in \eqref{eq:nr} are expressed in terms of the frequencies.

    Fix $3\le q\le r$ and a choice of signs $\boldsymbol\sigma$. On the space of complex multilinear forms on $E_{k_1}\times\cdots\times E_{k_q}$, equipped with the operator norm, the homological operator $\mathcal L_{\boldsymbol k,\boldsymbol\sigma}$ multiplies each coefficient in the eigenbasis by $\sum_i\sigma_i\omega_{j_i}$, where $j_i\in\mathcal C_{k_i}$. Empty packets may be omitted. If the numbers of positive and negative signs differ in at least one packet, \eqref{eq:nr} implies that this operator is invertible. Write $k_*=\max_i k_i$. By the Weyl law and the clustering condition, $\dim E_{k_i}\le C k_*^\beta$. Each coefficient of a multilinear form $B$ is bounded by $\|B\|_{\rm op}$. For unit vectors $u_i\in E_{k_i}$, applying the Cauchy-Schwarz inequality to the sum over the eigenmode indices in $(\mathcal L_{\boldsymbol k,\boldsymbol\sigma}^{-1}B) (u_1,\ldots,u_q)$ gives
    \begin{equation}\label{eq:frequency-block-inverse}
        \|\mathcal L_{\boldsymbol k,\boldsymbol\sigma}^{-1}B\|_{\rm op} \le C_q k_*^{a_q}\prod_{i=1}^q(\dim E_{k_i})^{1/2}\|B\|_{\rm op} \le C_q k_*^{a_q+q\beta/2}\|B\|_{\rm op}.
    \end{equation}
    For $k_*\le N^2$, the norm of the inverse is therefore bounded by $C_q N^{2a_q+q\beta}<(N^{-2a_q-q\beta-2})^{-1}$ for all sufficiently large $N$. Hence a block in this range can be resonant at the threshold $N^{-2a_q-q\beta-2}$ in the sense of \cite[Definition~6.3]{BBGI} only if the signs balance in each packet.

    For $k_*>N^2$ and $k_3^*\le N$, the separation argument of \cite[Lemma~6.5]{BBGI} applies. Indeed, if $k_2^*\le N$ or the two largest packet indices carry the same sign, the bounded packet widths imply that the contribution of the two leading frequencies dominates the sum of the remaining ones. The inverse then has norm at most one for sufficiently large $N$.

    Thus a resonant block has either at least three indices greater than $N$, exactly two such indices with opposite signs, or all indices at most $N$ with balanced signs in each packet. These are precisely the three cases considered in the proof of \cite[Proposition~6.8]{BBGI}. Since $a_q\le a_r$ for $q\le r$, $\gamma=N^{-d_r}\le N^{-2a_q-q\beta-2}$. Every $\gamma$-resonant block is also resonant at this larger threshold. Hence the three energy estimates apply to each homogeneous component $\mathcal Z_q$ of $\mathcal Z$.

    By \cite[Definition~5.19]{BBGI},
    \[
        \|\mathcal Z\|_{\mathscr I^{\nu,n}_\gamma} =\max_{3\le q\le r} \gamma^{q-3}\|\mathcal Z_q\|_{\mathscr H_q^{\nu,n}}.
    \]
    Consequently, \eqref{eq:forced-bbgi-estimates} gives $\|\mathcal Z_q\|_{\mathscr H_q^{\nu,n}}\le C\gamma^{3-q}$ for $3\le q\le r$. With this dependence on $q$, \cite[Proposition~6.8]{BBGI} and the embeddings $X^s\subset X^{\nu+2}\subset X^{\nu+1}$ yield
    \begin{align*}
        |\{\ell,\mathcal Z_q\}(z)| &\le C\gamma^{3-q}a^2(C_D\varepsilon)^{q-2},\\
        |\{b^2,\mathcal Z_q\}(z)| &\le C\gamma^{3-q}b^2a(C_D\varepsilon)^{q-3},\\
        |\{a^2,\mathcal Z_q\}(z)| &\le C\gamma^{3-q} \left[a^{2-1/s}b^{1/s}(C_D\varepsilon)^{q-2} +a^3(C_D\varepsilon)^{q-3}\right].
    \end{align*}
    In these Poisson brackets, $\ell,b^2$ and $a^2$ denote the corresponding quadratic functionals of $z$. The terms with balanced signs in every packet commute with all three functionals by \eqref{eq:forced-packet-norm}. By \eqref{eq:forced-gamma-bounds}, $\sum_{q=3}^r(C_D\varepsilon/\gamma)^{q-3}$ is uniformly bounded for $\varepsilon_0$ sufficiently small. Since the linear flow preserves each packet norm, summing over $q$ and using \eqref{eq:forced-total-error} gives
    \begin{align}
        |(a^2)'| &\le C_D\big(\varepsilon a^{2-1/s}b^{1/s} +a^3+\varepsilon^r\big), \label{eq:forced-high-energy}\\
        |\ell'| &\le C_D\big(\varepsilon a^2+\varepsilon^r\big), \label{eq:forced-low-energy}\\
        |(b^2)'| &\le C_D\big(a b^2+\varepsilon^r\big). \label{eq:forced-l2-energy}
    \end{align}
    In particular, the coefficient of $b^2$ in \eqref{eq:forced-l2-energy} is $C_Da$, with $C_D$ independent of $N$ and $\gamma$.

    \textbf{The bootstrap argument.}\quad Since \eqref{eq:forced-high-energy} through \eqref{eq:forced-l2-energy} bound the absolute values of the derivatives, it suffices to consider $t\ge0$. Set $\tau:=r/(18s)$. In addition to $\|v(t)\|_s\le4D\varepsilon$, suppose that $a(t)\le\varepsilon^{r/8}$ on an interval $[0,T]\subset I_\varepsilon$, so that $T\le\varepsilon^{-\tau}$. Both inequalities hold strictly at $t=0$ by \eqref{eq:forced-prepared-data} and \eqref{eq:forced-initial-tail}.

    Since $b(0)\le a(0)$, Gronwall's inequality applied to \eqref{eq:forced-l2-energy} gives, for $0\le t\le T$,
    \begin{align}
        b(t)^2 &\le C\big(\varepsilon^{16r} +\varepsilon^{r-\tau}\big) \exp\big(C_D\varepsilon^{r/8-\tau}\big) \le\varepsilon^{r/2},\label{eq:forced-l2-closed}
    \end{align}
    where the last inequality follows from $r/8-\tau>0$ and $r-\tau>r/2$, since $s\ge3$. Substituting the resulting bound $b(t)\le\varepsilon^{r/4}$ and the assumed bound on $a(t)$ into \eqref{eq:forced-high-energy} yields
    \[
        |(a^2)'| \le C_D\left( \varepsilon^{1+r/4+r/(8s)} +\varepsilon^{3r/8}+\varepsilon^r\right).
    \]
    After integration over $[0,t]$, each term is $o(\varepsilon^{r/4})$. Indeed, the first two exponents after integration exceed $r/4$ by $1+5r/(72s)>0$ and $r/8-r/(18s)>0$, respectively, and $r-\tau>r/2$. Thus \eqref{eq:forced-initial-tail} gives $a(t)^2=o(\varepsilon^{r/4})$, which improves the bound on $a(t)$.

    Similarly, integrating \eqref{eq:forced-low-energy} gives
    \begin{equation}\label{eq:forced-low-closed}
        |\ell(t)-\ell(0)| \le C_D\left( \varepsilon^{1+r/4-\tau}+\varepsilon^{r-\tau}\right) =o(\varepsilon^2).
    \end{equation}
    Here $s\ge3$ and $r\ge32$ imply $r(1/4-1/(18s))>1$ and $r(1-1/(18s))>2$. Since $\|z(t)\|_s^2=\ell(t)+a(t)^2$ and $\ell(0)\le\|z(0)\|_s^2$, it follows that $\|z(t)\|_s^2\le C_{\rm in}^2\varepsilon^2+o(\varepsilon^2)$. Applying \eqref{eq:forced-flow-tame} to $\Psi^{-1}$ and decreasing $\varepsilon_0$ once more gives $\|v(t)\|_s\le2D\varepsilon<4D\varepsilon$. Both bounds are therefore strictly improved. By continuity, \eqref{eq:forced-stability-conclusion} holds throughout $I_\varepsilon$. If $F$ is prescribed on the full interval $[-T_\varepsilon,T_\varepsilon]$, the local existence theorem in $X^s$ gives continuation throughout that interval, since $Q$ is locally Lipschitz on $X^s$ and $v$ remains in a fixed small ball.

    \textbf{Passage to mild solutions.}\quad It remains to justify the change of variables and the energy identities for the regularity assumed in \eqref{eq:forced-polynomial-evolution}. Suppose first that $v(0)\in X^{s+1}$ and $F\in C(I;X^{s+1})$. Since $n\ge s+K+2$, the tame estimates for $Q$ give
    \[
        \|Q(v)\|_{s+1}\lesssim\|v\|_{s+1}\sum_{q=4}^M\|v\|_{1+\nu}^{q-2}.
    \]
    As long as $\|v(t)\|_s\le4D\varepsilon$, the sum on the right is bounded. The mild formulation and Gronwall's inequality therefore bound $\|v(t)\|_{s+1}$ on every compact subinterval of the bootstrap interval in terms of the initial norm and the integral of $\|F(t)\|_{s+1}$. Local continuation in $X^{s+1}$ then gives persistence of this regularity throughout the bootstrap interval. Since $\Psi$ preserves $X^{s+1}$ and is smooth on its domain in $X^s$, both $v$ and $z=\Psi(v)$ are continuously differentiable in time with values in $X^s$. This justifies the preceding calculations.

    For general data and forcing, apply the same finite spectral projection to $b_0,e_0$ and $F$. These projections preserve all the bounds in \eqref{eq:forced-polynomial-evolution} and \eqref{eq:forced-prepared-data}. On each compact subinterval of $I$, the projected forcing converges uniformly to $F$ in $X^s$, since the image of the subinterval under $F$ is compact. The corresponding strong solutions satisfy the preceding estimates with the same constants. For each fixed $\varepsilon$, successive applications of the local Lipschitz dependence estimate for \eqref{eq:forced-polynomial-evolution} give convergence in $C_tX^s$ on compact subintervals of $I_\varepsilon$. The integrated inequalities \eqref{eq:forced-high-energy} through \eqref{eq:forced-l2-energy} and the mild form of \eqref{eq:forced-normalized-evolution} therefore pass to the limit. This argument requires neither a uniform bound in $X^{s+1}$ nor a comparison with solutions of the unforced equation.
\end{proof}

\begin{remark}\label{rem:forced-jet-stopping}
    For $F=E_0$ in \eqref{eq:dyn-prepared-evolution}, Proposition~\ref{prop:dyn-preparation} gives $\|F(t)\|_s\le C_A\varepsilon^M$ only on the interval on which the time jets through order $J$ are bounded by $A\varepsilon$. For fixed $A$, choose $\varepsilon_0$ sufficiently small that $C_A\varepsilon^{M-r}\le1$ for every $0<\varepsilon<\varepsilon_0$. Then \eqref{eq:forced-polynomial-evolution} holds on this interval, and \eqref{eq:forced-stability-conclusion} gives a bound with a constant independent of $A$. This independence allows the bound on the time jets to be strictly improved without extending $F$ beyond the interval on which it is defined.

    The higher time derivatives of the original solution are continued by the variational equations in Lemma~\ref{lem:jet-domain}. Proposition~\ref{prop:forced-prepared-stability} gives no smallness estimate for those derivatives. For $s=s_c+J$, the estimate in $X^s$ applies to the prepared variable $v$ in \eqref{eq:forced-polynomial-evolution}. No invariance of $X^s$ under the original equation is required.
\end{remark}

\section{Proof of Theorem~\ref{thm:abstract}}\label{sec:main-proof}

Fix an integer $J\ge0$ and a real number $R\ge1$. Set $s=s_c+J$ and choose an integer $r\ge32$ such that $r/(18s)>R$. As in \eqref{eq:forced-integer-choices}, choose integers $K$ and $M$ satisfying
\[
    K>9r^2(2a_r+r\beta+3),\qquad M\ge16r+4.
\]
With $K$ fixed in terms of $J$ and $R$, let $B>0$ and suppose that $z_0$ satisfies \eqref{eq:abstract-data}.

By Proposition~\ref{prop:temporal-nf}, the change of variables $z=\Phi_M(w)$ transforms \eqref{eq:abstract-evolution} into
\[
    w_t=Lw+Q(w)+R_M(w),\qquad Q=X_{\mathcal Q_M}.
\]
The estimates for $Q$ and $R_M$ will be used in different spaces. Indeed, by Lemma~\ref{lem:temporal-localization}, the homogeneous terms of $\mathcal Q_M$ satisfy \eqref{eq:temporal-all-localization} for every $n\ge0$. By \cite[Lemma~5.16 and Remark~5.17]{BBGI} with $n\ge s+K+2$, $Q$ defines a continuous polynomial map
\[
    Q:X^{s_c+a}\longrightarrow X^{s_c+a}, \qquad 0\le a\le J+K.
\]
These maps agree on their common domains, and polarization gives the corresponding estimates for $Q_j$ in \eqref{eq:jets-Qj-definition}. For $R_M$, only \eqref{eq:temporal-remainder-jets} in $X^{s_c}$ is needed.

Fix a ball about zero in $X^{s_c}$ on which $g$, $\Phi_M^{\pm1}$ and $R_M$ are defined and all the derivatives used below are bounded. For sufficiently small $\varepsilon$, Lemma~\ref{lem:jet-domain} gives a unique local mild solution $z\in C^{J+2K}(I;X^{s_c})$ with $z(0)=z_0$. Since $\Phi_M^{-1}$ is smooth on this ball, $w=\Phi_M^{-1}(z)$ has the same time regularity. Set
\[
    W_j(t)=\partial_t^jw(t),\qquad 0\le j\le J+2K.
\]

\textbf{Estimates at $t=0$.}\quad By Lemma~\ref{lem:jet-interpolation} applied to $w=\Phi_M^{-1}(z)$,
\begin{equation}\label{eq:proof-two-initial-jet-sizes}
    \max_{j\le J}\norm{W_j(0)}_{X^{s_c}} \le C_{\rm lo}\varepsilon, \qquad \max_{j\le J+K}\norm{W_j(0)}_{X^{s_c}} \le C_{\rm hi}'\sqrt\varepsilon.
\end{equation}
Here $C_{\rm lo}$ is independent of $B$, whereas $C_{\rm hi}'$ may depend on $B$. More precisely, for each fixed $N$ and sufficiently small $\delta>0$, the chain rule gives
\[
    \mathfrak J_N(z_0)\le\delta \quad\Longrightarrow\quad \max_{0\le j\le N}\norm{W_j(0)-z_0^{(j)}}_{X^{s_c}} \lesssim_{M,N}\delta^3.
\]
Indeed, $\Phi_M^{-1}-\mathrm{Id}$ vanishes to order three. For $a<3$, its differential of order $a$ at $z_0$ is $O(\delta^{3-a})$ and the $a$ jet factors contribute $O(\delta^a)$. For $a\ge3$, the jet factors alone give $O(\delta^3)$. The same estimate holds with $\Phi_M$ in place of $\Phi_M^{-1}$ and the roles of $z$ and $w$ interchanged. At order $J+2K$, boundedness of the initial jets of $w$ follows directly from the chain rule.

To verify \eqref{eq:forced-prepared-data}, set
\[
    v(0)=P_{J,0}(W_J(0)).
\]
For $J=0$, this gives $v(0)=w(0)$. By Lemma~\ref{lem:dyn-terminal-map} and the first estimate in \eqref{eq:proof-two-initial-jet-sizes}, $\norm{v(0)}_{X^s}\lesssim_{J,R}\varepsilon$.

The second estimate in \eqref{eq:proof-two-initial-jet-sizes} allows the same construction up to order $J+K$ at $t=0$. Indeed, Lemma~\ref{lem:jet-domain} applied to the equation for $w$ gives the domain conditions and the recursion in Lemma~\ref{lem:dyn-short-long}, with $F_j=\left.\partial_t^jR_M(w(t))\right|_{t=0}$. By Lemma~\ref{lem:jets-differentiated-remainder}, $\max_{j<J+K}\norm{F_j}_{X^{s_c}}\lesssim_{J,R,B}\varepsilon^{M/2}$. Comparing the two preparations by Lemma~\ref{lem:dyn-short-long} gives
\begin{equation}\label{eq:proof-prepared-high-data}
    v(0)=b_0+e_0,\qquad \norm{b_0}_{X^{s+K}}\le C_{\rm hi}\sqrt\varepsilon, \qquad \norm{e_0}_{X^s}\le C_{\rm err}\varepsilon^{M/2}.
\end{equation}
For $J=0$, this is the decomposition of $w(0)$ in Lemma~\ref{lem:finite-jet-preparation}. By equivalence of norms, the same estimates hold in the packet norms of Section~\ref{sec:forced-prepared-stability}, after increasing $C_{\rm hi}$ and $C_{\rm err}$ if necessary. In particular, $\norm{v(0)}_s\le C_{\rm in}\varepsilon$ with $C_{\rm in}\ge1$ independent of $B$. Thus \eqref{eq:forced-prepared-data} holds, with only $C_{\rm hi}$ and $C_{\rm err}$ allowed to depend on $B$.

\textbf{Estimate for the prepared solution.}\quad Set $T_\varepsilon=\varepsilon^{-r/(18s)}$. Consider first $0\le t\le T_\varepsilon$. The constant $A>C_{\rm lo}$ in the following estimate will be chosen below. On the maximal interval starting at zero on which $z$ and $w$ remain in the fixed ball and
\begin{equation}\label{eq:proof-jet-stopping}
    \max_{0\le j\le J}\norm{W_j(t)}_{X^{s_c}}\le A\varepsilon,
\end{equation}
set
\[
    V(t)=P_J(W_J(t)),\qquad v(t)=V_0(t).
\]
By \eqref{eq:proof-two-initial-jet-sizes}, the inequality in \eqref{eq:proof-jet-stopping} is strict at $t=0$. Since $J+2K\ge J+1$, the derivative $W_{J+1}$ exists. Proposition~\ref{prop:dyn-preparation} therefore applies with $\delta=\varepsilon$ and $C_0=A$, without any smallness assumption on $W_{J+1}$. It gives a continuous function $E_0$ with values in $X^s$ such that
\begin{equation}\label{eq:proof-dynamic-forcing}
    \begin{aligned}
        &v_t=Lv+Q(v)+E_0(t),\qquad \norm{E_0(t)}_{X^s}\le C_A\varepsilon^M,\\
        &\max_{j\le J}\norm{W_j(t)-V_j(t)}_{X^{s_c}} \le C_A\varepsilon^M.
    \end{aligned}
\end{equation}
Since $M>r$, equivalence of norms gives $\norm{E_0(t)}_s\le\varepsilon^r$ for sufficiently small $\varepsilon$, depending on $A$. By Proposition~\ref{prop:forced-prepared-stability} and \eqref{eq:proof-prepared-high-data},
\begin{equation}\label{eq:proof-prepared-target-small}
    \norm{v(t)}_s\le 2(C_{\rm in}+1)\varepsilon
\end{equation}
throughout this interval. The constant in \eqref{eq:proof-prepared-target-small} is independent of $A$. No extension of $E_0$ beyond the interval is needed.

\textbf{Estimates for the time derivatives of $w$.}\quad To improve \eqref{eq:proof-jet-stopping}, it remains to estimate $V_1,\ldots,V_J$ in terms of $v$. By \eqref{eq:dyn-terminal-recursion},
\[
    V_0=v,\qquad V_{j+1}=LV_j+Q_j(V_0,\ldots,V_j),\qquad 0\le j<J.
\]
For $\norm{v}_{X^s}$ sufficiently small, this recursion gives
\[
    \norm{V_j}_{X^{s-j}}\le C_j\norm{v}_{X^s}, \qquad 0\le j\le J.
\]
Indeed, the assertion holds for $j=0$. If it holds through order $j<J$, then $V_0,\ldots,V_j$ belong to $X^{s-j}$. By \eqref{eq:jets-Qj-size} and the boundedness of $L:X^{s-j}\to X^{s-j-1}$,
\[
    \norm{V_{j+1}}_{X^{s-j-1}} \lesssim_{J,Q,L} \norm{v}_{X^s}+\norm{v}_{X^s}^3.
\]
Since $s-j\ge s_c$ for $0\le j\le J$, it follows that
\begin{equation}\label{eq:proof-recover-prepared-jets}
    \max_{j\le J}\norm{V_j}_{X^{s_c}} \le C_{J,Q,L}\norm{v}_{X^{s_c+J}}.
\end{equation}
Both the radius of the ball in $X^s$ and $C_{J,Q,L}$ can be chosen independently of $A$.

Combining \eqref{eq:proof-dynamic-forcing} through \eqref{eq:proof-recover-prepared-jets} and using the equivalence of norms once more gives
\[
    \max_{j\le J}\norm{W_j(t)}_{X^{s_c}} \le C_{J,Q,L}\norm{v(t)}_{X^s}+C_A\varepsilon^M \le C_*\varepsilon+C_A\varepsilon^M,
\]
where $C_*$ is independent of $A$ and $B$. Choose
\[
    A>4\max(C_{\rm lo},C_*,1).
\]
With $A$ fixed, take $\varepsilon_0$ sufficiently small that the preceding estimates hold and $C_A\varepsilon^{M-1}<A/4$ for $0<\varepsilon<\varepsilon_0$. Then
\[
    \max_{j\le J}\norm{W_j(t)}_{X^{s_c}} <\tfrac12 A\varepsilon.
\]
This improves \eqref{eq:proof-jet-stopping}. The chain rule applied to $z=\Phi_M(w)$ now gives
\[
    \max_{0\le j\le J}\norm{\partial_t^jz(t)}_{X^{s_c}} \lesssim_{J,R}\varepsilon.
\]

\textbf{Continuation of the solution.}\quad The estimates for $j=0$ keep $z$ and $w$ in the interior of the fixed ball. By \eqref{eq:jets-variational-persistence}, successive applications of Gronwall's inequality bound the derivatives of $z$ through order $J+2K$ on each finite interval. These bounds may depend on the length of the interval. At a finite endpoint, the variation of constants formula gives limits for these derivatives in $X^{s_c}$, and the closedness of $L$ preserves \eqref{eq:nonlinear-jet-domain} there. Thus Lemma~\ref{lem:jet-domain} and the strict improvement of \eqref{eq:proof-jet-stopping} allow continuation up to $T_\varepsilon$.

The energy estimates in Proposition~\ref{prop:forced-prepared-stability} bound the absolute values of the time derivatives of the energies. The same argument therefore applies for negative times. Thus the bound in \eqref{eq:abstract-stability} holds for $|t|\le T_\varepsilon$. Since $r/(18s)>R$, this proves the asserted estimate for $|t|\le\varepsilon^{-R}$. Finally, if $z_0\in\mathcal D_g^N(X^{s_c})$ for some $N>J+2K$, Lemma~\ref{lem:jet-domain} also gives $z\in C^N([-T_\varepsilon,T_\varepsilon];X^{s_c})$.\qed

\section{Application to the Dirichlet Klein-Gordon equation}

\subsection{Statement of the main result}

Let $\mathcal M$ be a fixed smooth compact Riemannian manifold of dimension $d=2$ or $3$, with nonempty smooth boundary. Denote by $\Delta$ the Laplace-Beltrami operator on $\mathcal M$. Let $f\in C^\infty(\overline{\mathcal M}\times\R;\R)$ satisfy
\begin{equation}\label{eq:cubic-vanishing}
    f(x,0)=\partial_u f(x,0)=\partial_u^2 f(x,0)=0.
\end{equation}
Consider
\begin{equation}\label{eq:kg}
    u_{tt}-\Delta u+mu+f(x,u)=0,\qquad \gamma u=0,\qquad m>0.
\end{equation}

For an integer $S\ge4$ and initial data $(u_0,p_0)\in H^S\times H^{S-1}$, define the physical jets $U_0,\ldots,U_S$ recursively by
\begin{equation}\label{eq:compat-recursion}
    \begin{aligned}
        U_0&=u_0,\qquad U_1=p_0,\\
        U_{j+2}&=\Delta U_j-mU_j-\mathcal N_j,\\
        \mathcal N_j&=\left.\partial_t^j f\left(x,\sum_{a=0}^j\frac{t^a}{a!}U_a\right)\right|_{t=0},
    \end{aligned}
    \qquad 0\le j\le S-2.
\end{equation}
For instance, if $f(x,u)=u^3$, then $\mathcal N_j=\sum_{a+b+c=j} j!/(a!b!c!)\,U_aU_bU_c$. Set
\begin{equation}\label{eq:compat-set}
    \mathcal M_f^S= \{(u_0,p_0)\in H^S\times H^{S-1}:\gamma U_j=0, \ 0\le j\le S-1\}.
\end{equation}
The recursion gives $U_j\in H^{S-j}$ for $0\le j\le S$. Since $S-j\ge1$ for $0\le j\le S-1$, all traces in the definition of $\mathcal M_f^S$ are well defined by the Sobolev trace theorem.

\begin{theorem}\label{thm:main}
    For each fixed Riemannian manifold $\mathcal M$ as above, there exists a set $\mathfrak M\subset(0,\infty)$ of full measure depending only on $\mathcal M$ such that the following holds.

    Fix $m\in\mathfrak M$. For any integer $h\ge4$ and any $R\ge1$, there exists an integer $K=K(h,R)\ge1$ such that for every $B>0$, there exists $\varepsilon_0=\varepsilon_0(h,R,B)>0$ with the following property.

    Set $S=h+2K$. If the initial data $(u_0,p_0)$ satisfy
    \begin{equation}\label{eq:geometric-data}
        \begin{aligned}
            &(u_0,p_0)\in\mathcal M_f^S,\\
            &\norm{u_0}_{H^S}+\norm{p_0}_{H^{S-1}}\le B,\\
            &\norm{u_0}_{H^h}+\norm{p_0}_{H^{h-1}} \le\varepsilon<\varepsilon_0,
        \end{aligned}
    \end{equation}
    with $\varepsilon>0$, then there exists a unique solution
    \[
        u\in C([-\varepsilon^{-R},\varepsilon^{-R}];H^S) \cap C^1([-\varepsilon^{-R},\varepsilon^{-R}];H^{S-1})
    \]
    to \eqref{eq:kg} with initial data $u(0)=u_0$ and $u_t(0)=p_0$, satisfying
    \begin{equation}\label{eq:target-bound}
        \norm{u(t)}_{H^h}+\norm{u_t(t)}_{H^{h-1}} \lesssim_{h,R}\varepsilon, \qquad |t|\le\varepsilon^{-R}.
    \end{equation}
\end{theorem}

In the above theorem, the dependence on the fixed geometry, $f$ and $m$ is omitted from the notation.

To prove Theorem~\ref{thm:main} for every integer $h\ge4$, it suffices to apply Theorem~\ref{thm:abstract} with $h_0=4$, $s_c=7/2$, and $J=h-4$. Proposition~\ref{prop:physical-small-jets} and Remark~\ref{rem:physical-bounded-jets} give the required initial jet estimates from \eqref{eq:geometric-data}. The detailed proof is given in Subsection~\ref{subsec:kg-proof}.

It is worth noting that Theorem~\ref{thm:main} applies to smooth bounded domains in $\mathbb R^d$, $d\in\{2,3\}$, equipped with any fixed smooth Riemannian metric. Examples include the Euclidean disk $B^2$, the ball $B^3$, smooth annuli, and domains with several boundary components. Thus arbitrarily high ordinary Sobolev stability is obtained without increasing the base index $s_c$.

\subsection{Verification of the assumptions}

This subsection verifies the assumptions of Theorem~\ref{thm:abstract} for the Klein-Gordon equation \eqref{eq:kg}.

Denote by $\Delta_D$ the Dirichlet realization of $\Delta$ on $L^2(\mathcal M)$, with domain $H^2\cap H_0^1$. Set $\Lambda=(-\Delta_D+m)^{1/2}$. With $p=u_t$, introduce
\begin{equation}\label{eq:canonical}
    z=\frac{\Lambda^{1/2}u+\ii\Lambda^{-1/2}p}{\sqrt2},\qquad \mathcal U(z)=\frac{\Lambda^{-1/2}(z+\bar z)}{\sqrt2}.
\end{equation}
Thus $u=\mathcal U(z)$. This change of variables transforms \eqref{eq:kg} into the Hamiltonian system \eqref{eq:abstract-evolution}, with
\begin{equation}\label{eq:hamiltonian}
    H=H_0+G,\qquad G(z)=\int_{\mathcal M}F(x,\mathcal U(z))\,dV_{\rm met},\qquad F(x,u)=\int_0^u f(x,v)\,dv.
\end{equation}
Its nonlinear vector field is
\[
    g(z)=-\frac{\ii}{\sqrt2}\Lambda^{-1/2}f(x,\mathcal U(z)).
\]

For $s\ge0$, set
\[
    H_D^s=\Dom((1-\Delta_D)^{s/2}).
\]
Since $m>0$ is fixed, $X^s=H_D^s$ with equivalent norms. For $s\ge0$ with $s\notin\{2j+\tfrac12:j\in\mathbb N_0\}$, the Dirichlet domain characterization gives
\begin{equation}\label{eq:spectral-domain}
    H_D^s = \left\{ v\in H^s:\gamma\Delta^jv=0 \text{ for all }j\in\mathbb N_0 \text{ with }2j+\tfrac12<s \right\}.
\end{equation}
On this subspace the spectral norm is equivalent to the ordinary Sobolev norm in $H^s$ (see \cite[Definition~2.1, Theorem~2.2 and Section~6.2]{Grubb}). At the excluded indices, the corresponding Lions-Magenes conditions apply. The nonlinear mapping argument below only uses \eqref{eq:spectral-domain} at integer indices.

\begin{lemma}\label{lem:geometric-spaces}
    Suppose that $d=2,3$ and \eqref{eq:cubic-vanishing} holds. For either $h_0\in\{4,5\}$, Assumption~\ref{ass:nonlinear} holds with
    \[
        b=\nu=\tfrac32,\qquad s_c=h_0-\tfrac12.
    \]
    If $f(x,u)=a(x)u^3$, it also holds with $b=\tfrac12$, $\nu=1$, and the same values of $s_c$.
\end{lemma}
\begin{proof}
    Fix $h_0\in\{4,5\}$ and let $r\in\{2,h_0\}$. The map $\mathcal U$ sends $X^{r-1/2}$ continuously into $H_D^r$. Since $r>d/2$, smooth composition defines a smooth map $u\mapsto f(x,u)$ from $H^r$ to $H^r$.

    If $u\in H_D^r$, then $\gamma f(x,u)=0$. For $r=h_0$, the additional identity $\gamma\Delta f(x,u)=0$ follows from the factorization $f(x,u)=u^3a_*(x,u)$, where $a_*$ is smooth. Indeed, every term obtained by taking at most two spatial derivatives contains an undifferentiated factor $u$, whose boundary trace vanishes. Thus \eqref{eq:spectral-domain} gives
    \[
        f(x,u)\in H_D^{r-1}.
    \]
    These trace identities, together with the equivalence of the spectral and ordinary Sobolev norms on $H_D^{r-1}$, show that $u\mapsto f(x,u)$ is smooth from $H_D^r$ to $H_D^{r-1}$. Applying $\Lambda^{-1/2}$ proves that $g$ is smooth on each of the two fixed spaces.

    Smooth composition with $F$, followed by integration, also shows that $G$ is smooth on $X^{3/2}$. Its Hamiltonian vector field is the map $g$ defined above, and $G(0)=0$. The mapping properties just proved hold on the whole spaces. Hence a sufficiently small open ball $U_b$ in $X^{3/2}$, together with $U_c=U_b\cap X^{s_c}$, satisfies the domain requirements of Assumption~\ref{ass:nonlinear}. The two restrictions of $g$ agree because they are given by the same formula, and \eqref{eq:cubic-vanishing} implies
    \[
        g_b(0)=Dg_b(0)=D^2g_b(0)=0.
    \]

    If $f(x,u)=a(x)u^3$, the embedding $H_0^1\hookrightarrow L^6$ gives a bounded trilinear map
    \[
        (u_1,u_2,u_3)\mapsto a\,u_1u_2u_3 \quad\text{from }(H_0^1)^3\text{ to }L^2.
    \]
    Hence $g$ is a continuous cubic polynomial on $X^{1/2}$. Moreover,
    \[
        G(z)=\frac14 \int_{\mathcal M}a(x)\mathcal U(z)^4\,dV_{\rm met}
    \]
    is a continuous quartic polynomial on $X^{1/2}$, by $H_0^1\hookrightarrow L^4$. Both maps are therefore smooth, and the same restriction argument applies with $b=\tfrac12$.

    Finally, $s_c\ge\nu+2$ in all the stated cases.
\end{proof}

The choice $h_0=4$ is sufficient for all integer Sobolev indices $h\ge4$. For $h\ge5$, the choice $h_0=5$ reduces the order $J=h-h_0$ of the highest time derivative to be controlled by one, at the expense of increasing the base index $s_c$ from $7/2$ to $9/2$. In particular, for $h=5$, the latter choice gives $J=0$, so that the stability estimate in $X^{9/2}$ directly yields the desired Sobolev bound.

It remains to verify Assumption~\ref{ass:spectral}. Denote by $(\lambda_j^2)_{j\ge1}$ the eigenvalues of $-\Delta_D$, arranged in nondecreasing order and counted with multiplicity. Since $\Lambda=(-\Delta_D+m)^{1/2}$, the linear frequencies of \eqref{eq:kg} are
\[
    \omega_j(m)=\sqrt{\lambda_j^2+m},\qquad j\ge1.
\]

\begin{proposition}\label{prop:mass}
    There exists a set $\mathfrak M\subset(0,\infty)$ of full measure, depending only on $\mathcal M$, such that for every $m\in\mathfrak M$, the frequencies $(\omega_j(m))_{j\ge1}$ satisfy Assumption~\ref{ass:spectral} with $\beta=d$.
\end{proposition}
\begin{proof}

    The Weyl law, for example \cite[Corollary~1.2 and Example~3.3]{BNR}, gives $\#\{j:\lambda_j\le T\}\asymp T^d$ as $T\to\infty$. Following the construction in \cite[Lemma~4.2]{BBGI}, the spectrum can be partitioned into $\mathcal C_k$ with a separating gap in each interval $[k-1/2,k]$. Eigenvalues on opposite sides of this gap satisfy $|\lambda_i-\lambda_j|\gtrsim k^{-d}$. This construction is independent of $m$. Thus the Weyl and clustering conditions hold with $\beta=d$ and $\Upsilon=1$.

    It remains to verify the nonresonance condition \eqref{eq:nr}. The argument in the proof of \cite[Proposition~7]{DI17} is given for $n+2$ frequencies with $n\ge1$, corresponding to $q\ge3$ here. The cases $q=1,2$ are treated separately below. Writing $\mu>0$ for the mass parameter in \cite{DI17}, the frequencies there have the form $\sqrt{\lambda_j^2+\mu^2}$. The change of variables $m=\mu^2$ maps sets of measure zero to sets of measure zero, since it is locally Lipschitz on $(0,\infty)$. For each fixed $q\ge3$, the argument of \cite[Proposition~7]{DI17} gives \eqref{eq:nr} for almost every $m>0$ once the following two polynomial bounds are verified. For $T\ge1$, the first is
    \begin{equation}\label{eq:spectral-tuple-count}
        \#\left\{(j_1,\ldots,j_q)\in\mathbb N^q: \max_{1\le\ell\le q}\lambda_{j_\ell}\le T\right\} \lesssim_q T^{qd}.
    \end{equation}
    The second is needed only when $q=2p$ and the numbers of positive and negative signs are both $p$. Write $i_1,\ldots,i_p$ and $j_1,\ldots,j_p$ for the respective indices. If all the corresponding eigenvalues are at most $T$ and
    \[
        \#\{a:i_a\in\mathcal C_k\} \ne\#\{a:j_a\in\mathcal C_k\} \qquad\text{for some }k,
    \]
    then the required bound is
    \begin{equation}\label{eq:matching-separation}
        \min_{\tau\in\mathfrak S_p}\sum_{a=1}^{p} |\lambda_{i_a}^2-\lambda_{j_{\tau(a)}}^2|^2 \gtrsim_q T^{-2(d-1)},
    \end{equation}
    where $\mathfrak S_p$ denotes the permutations of $\{1,\ldots,p\}$. The first bound follows from
    \begin{equation*}
        \#\left\{(j_1,\ldots,j_q): \max_\ell\lambda_{j_\ell}\le T\right\} =\bigl(\#\{j:\lambda_j\le T\}\bigr)^q \lesssim_q T^{qd}.
    \end{equation*}
    For the second, every $\tau\in\mathfrak S_p$ pairs at least one positive index with a negative index in a different packet. The corresponding eigenvalues lie on opposite sides of a gap in $[k-1/2,k]$, where
    \[
        k\lesssim T,\qquad \lambda_{i_a}+\lambda_{j_{\tau(a)}}\gtrsim k.
    \]
    Consequently,
    \begin{equation*}
        |\lambda_{i_a}^2-\lambda_{j_{\tau(a)}}^2| =|\lambda_{i_a}-\lambda_{j_{\tau(a)}}| (\lambda_{i_a}+\lambda_{j_{\tau(a)}}) \gtrsim k^{1-d}\gtrsim T^{-(d-1)},
    \end{equation*}
    which proves \eqref{eq:matching-separation}. The argument in \cite[Proposition~7]{DI17} requires only a polynomial lower bound, so the precise exponent in \eqref{eq:matching-separation} is immaterial. These bounds yield \eqref{eq:nr} on a set $\mathfrak M_q\subset(0,\infty)$ of full measure.

    For $q=1$, $\omega_j(m)\ge\sqrt m>0$. For $q=2$, equal signs are handled by positivity and opposite signs in different packets are handled by
    \begin{equation*}
        |\omega_i(m)-\omega_j(m)| =\frac{|\lambda_i^2-\lambda_j^2|} {\omega_i(m)+\omega_j(m)} \gtrsim_m \bigl(1+\max\{\omega_i(m),\omega_j(m)\}\bigr)^{-d}.
    \end{equation*}
    Thus \eqref{eq:nr} holds for $q=1,2$ for every $m>0$, and $\mathfrak M_1=\mathfrak M_2=(0,\infty)$.

    The set
    \[
        \mathfrak M=\bigcap_{q\ge1}\mathfrak M_q
    \]
    has full measure in $(0,\infty)$, and Assumption~\ref{ass:spectral} holds for every $m\in\mathfrak M$.
\end{proof}

\section{Proof of Theorem~\ref{thm:main}}

\subsection{Time jets and Sobolev regularity}

With Assumptions~\ref{ass:spectral} and \ref{ass:nonlinear} verified, it remains to relate the initial data and the stability estimates in Theorem~\ref{thm:abstract} to those in Theorem~\ref{thm:main}.

Fix a base index $h_0\in\{4,5\}$ and set
\[
    s_c=h_0-\tfrac12.
\]
For an integer $J\ge0$, the ordinary Sobolev index to be controlled is
\[
    h=h_0+J.
\]
All Sobolev spaces without the subscript $D$ are ordinary Sobolev spaces on the fixed smooth manifold with boundary. For brevity, set
\[
    E_s(u,p)=\norm{u}_{H^s}+\norm{p}_{H^{s-1}}.
\]
Recall the physical jets and the nonlinear compatibility conditions in \eqref{eq:compat-recursion} and \eqref{eq:compat-set}. The following proposition shows that compatible physical initial data give rise to nonlinear time jets in the fixed space $X^{s_c}$.

\begin{proposition}\label{prop:physical-small-jets}
    Fix $h_0\in\{4,5\}$ and an integer $N\ge0$, and put $S=N+h_0$. If $(u_0,p_0)\in\mathcal M_f^S$ and $E_S(u_0,p_0)\le\delta\le1$, then
    \begin{equation}\label{eq:jets-physical-fixed-spaces}
        \begin{aligned}
            &U_j\in H_D^{h_0},\qquad U_{j+1}\in H_D^{h_0-1},\\
            &\norm{U_j}_{H_D^{h_0}} +\norm{U_{j+1}}_{H_D^{h_0-1}} \lesssim_{N,h_0}\delta,
        \end{aligned}
        \qquad 0\le j\le N.
    \end{equation}
    Define
    \[
        Z_j=\frac{\Lambda^{1/2}U_j+ \ii\Lambda^{-1/2}U_{j+1}}{\sqrt2}, \qquad 0\le j\le N.
    \]
    These vectors belong to $X^{s_c}$ and satisfy
    \[
        \max_{0\le j\le N}\norm{Z_j}_{X^{s_c}} \lesssim_{N,h_0}\delta.
    \]
    In addition, if $z_0:=Z_0\in U_c$, then
    \[
        z_0\in\mathcal D_g^N(X^{s_c}),\qquad z_0^{(j)}=Z_j,\qquad 0\le j\le N.
    \]
    Consequently, for some $T>0$, the local mild solution of \eqref{eq:abstract-evolution} with initial value $z_0$ satisfies
    \[
        z\in C^N((-T,T);X^{s_c}),\qquad \partial_t^jz(0)=Z_j,\qquad 0\le j\le N.
    \]
\end{proposition}
\begin{proof}
    By \eqref{eq:compat-recursion}, $U_j\in H^{S-j}$ for $0\le j\le S$ with norm $O(\delta)$. Indeed, for $2\le j\le S$, the nonlinear term $\mathcal N_{j-2}$ involves only $U_0,\ldots,U_{j-2}$, each of which belongs by induction to $H^{S-j+2}$. Since $S-j+2\ge2>d/2$, the space $H^{S-j+2}$ is a Banach algebra. Smooth composition and the factorization $f(x,u)=u^3a_*(x,u)$ then give the asserted estimates by induction.

    The same factorization yields the boundary identities needed to apply \eqref{eq:spectral-domain}. For $0\le j\le S-3$, Leibniz's formula gives
    \[
        \mathcal N_j = \sum_{\substack{a,b,c,q\ge0\\a+b+c+q=j}} \frac{j!}{a!\,b!\,c!\,q!} U_aU_bU_c \left. \partial_t^q a_*\!\left( x,\sum_{r=0}^{j}\frac{t^r}{r!}U_r \right) \right|_{t=0}.
    \]
    Since $\Delta$ has order two, each term in $\Delta\mathcal N_j$ contains at least one of $U_a,U_b,U_c$ without spatial derivatives. Its trace vanishes by \eqref{eq:compat-set}. Consequently,
    \begin{equation}\label{eq:nonlinear-low-traces}
        \gamma\mathcal N_j=0,\qquad \gamma\Delta\mathcal N_j=0, \qquad 0\le j\le S-3.
    \end{equation}
    Both traces are well defined because $\mathcal N_j\in H^{S-j}\subset H^3$ in this range.

    To establish \eqref{eq:jets-physical-fixed-spaces} for both choices of $h_0$, the remaining trace conditions can now be obtained from the physical recursion. By \eqref{eq:compat-recursion} and \eqref{eq:nonlinear-low-traces},
    \[
        \gamma\Delta U_j = \gamma U_{j+2}+m\gamma U_j +\gamma\mathcal N_j =0, \qquad 0\le j\le S-3.
    \]
    When $h_0=5$, one further Laplacian gives
    \[
        \gamma\Delta^2U_j = \gamma\Delta U_{j+2} +m\gamma\Delta U_j +\gamma\Delta\mathcal N_j =0, \qquad 0\le j\le N.
    \]
    For $0\le j\le N$, the inequalities $S-j\ge h_0$ and $S-j-1\ge h_0-1$, together with these trace identities and \eqref{eq:spectral-domain}, imply
    \[
        U_j\in H_D^{h_0},\qquad U_{j+1}\in H_D^{h_0-1}.
    \]
    The equivalence of the spectral and ordinary Sobolev norms on these spaces yields
    \[
        \norm{U_j}_{H_D^{h_0}} +\norm{U_{j+1}}_{H_D^{h_0-1}} \asymp_{h_0} \norm{U_j}_{H^{h_0}} +\norm{U_{j+1}}_{H^{h_0-1}} \lesssim_{N,h_0}\delta, \qquad 0\le j\le N.
    \]
    The bounded maps
    \[
        \Lambda^{1/2}:H_D^{h_0}\longrightarrow X^{s_c}, \qquad \Lambda^{-1/2}:H_D^{h_0-1}\longrightarrow X^{s_c}
    \]
    therefore give
    \[
        \norm{Z_j}_{X^{s_c}} \lesssim_{h_0} \norm{U_j}_{H_D^{h_0}} +\norm{U_{j+1}}_{H_D^{h_0-1}} \lesssim_{N,h_0}\delta, \qquad 0\le j\le N.
    \]

    Assume now that $z_0=Z_0\in U_c$. For $N\ge1$, it remains to verify the domain conditions and the recursion in \eqref{eq:nonlinear-jet-domain}. Since the physical jets $(U_j)_{0\le j\le N+1}$ are real valued, \eqref{eq:canonical} gives
    \[
        \mathcal U(Z_a) = \frac{\Lambda^{-1/2} \bigl(Z_a+\overline{Z_a}\bigr)}{\sqrt2} = U_a, \qquad 0\le a\le N.
    \]
    Hence, by the definitions of $g_j$ and $\mathcal N_j$,
    \[
        g_j(Z_0,\ldots,Z_j) = -\frac{\ii}{\sqrt2}\Lambda^{-1/2}\mathcal N_j \in X^{s_c}, \qquad 0\le j<N,
    \]
    where the membership in $X^{s_c}$ follows from Lemma~\ref{lem:geometric-spaces}.

    Moreover, since $U_j\in H_D^{h_0}\subset\Dom(\Lambda^2)$ for $0\le j\le N$, the physical recursion can be written as
    \[
        U_{j+2} =-\Lambda^2U_j-\mathcal N_j, \qquad 0\le j<N.
    \]
    Consequently, in $X^{s_c-1}$,
    \[
        \begin{aligned}
            Z_{j+1} &= \frac{ \Lambda^{1/2}U_{j+1} -\ii\Lambda^{3/2}U_j -\ii\Lambda^{-1/2}\mathcal N_j }{\sqrt2}\\
            &=LZ_j+g_j(Z_0,\ldots,Z_j), \qquad 0\le j<N.
        \end{aligned}
    \]
    Both $Z_{j+1}$ and $g_j(Z_0,\ldots,Z_j)$ belong to $X^{s_c}$. Since $L^{-1}:X^{s_c}\to X^{s_c+1}$ is bounded,
    \[
        Z_j = L^{-1}\bigl( Z_{j+1}-g_j(Z_0,\ldots,Z_j) \bigr) \in X^{s_c+1} =\Dom(L;X^{s_c}), \qquad 0\le j<N.
    \]
    Together with $Z_N\in X^{s_c}$ and $Z_0=z_0$, this verifies \eqref{eq:nonlinear-jet-domain}. Thus $z_0\in\mathcal D_g^N(X^{s_c})$, and the recursively defined initial jets satisfy $z_0^{(j)}=Z_j$ for $0\le j\le N$. Lemma~\ref{lem:jet-domain} then gives
    \[
        z\in C^N((-T,T);X^{s_c}),\qquad \partial_t^jz(0)=z_0^{(j)}=Z_j, \qquad 0\le j\le N.
    \]
    For $N=0$, the conclusion follows from $Z_0\in U_c=\mathcal D_g^0(X^{s_c})$ and local existence of a continuous mild solution in $X^{s_c}$.
\end{proof}

\begin{remark}\label{rem:physical-bounded-jets}
    If the smallness assumption in Proposition~\ref{prop:physical-small-jets} is replaced by $E_S(u_0,p_0)\le B$ for some fixed $B>0$, the same conclusions hold, with the norm estimates replaced by
    \[
        \max_{0\le j\le N} \left( \norm{U_j}_{H_D^{h_0}} +\norm{U_{j+1}}_{H_D^{h_0-1}} +\norm{Z_j}_{X^{s_c}} \right) \lesssim_{N,h_0,B}1.
    \]
    Indeed, the same finite induction, using Sobolev multiplication and smooth composition estimates on bounded sets, gives
    \[
        \max_{0\le j\le S}\norm{U_j}_{H^{S-j}} \lesssim_{N,h_0,B}1.
    \]
    The rest of the proof remains unchanged.
\end{remark}

For $(u_0,p_0)\in\mathcal M_f^h$ with $E_h(u_0,p_0)$ sufficiently small, Proposition~\ref{prop:physical-small-jets}, applied with $N=J$, gives
\[
    z_0=Z_0\in\mathcal D_g^J(X^{s_c}), \qquad \mathfrak J_J(z_0) = \max_{0\le j\le J}\norm{Z_j}_{X^{s_c}} \lesssim_{h_0,J}E_h(u_0,p_0).
\]
To deduce \eqref{eq:target-bound} from \eqref{eq:abstract-stability}, an estimate in the opposite direction is needed. Theorem~\ref{thm:abstract} also gives continuity of the time derivatives through order $J+2K$ in $X^{s_c}$, with a smallness estimate only through order $J$. The following proposition separates the recovery of ordinary Sobolev regularity from the estimate of the corresponding norm.

\begin{proposition}\label{prop:quantitative-physical-jets}
    Fix $h_0\in\{4,5\}$ and an integer $J\ge0$. Set $h=h_0+J$ and $s_c=h_0-\tfrac12$. Let $z\in C^J(I;X^{s_c})$ be a mild solution of \eqref{eq:abstract-evolution} with $z(I)\subset U_c$. Then the corresponding physical variables $(u,p)$ satisfy
    \[
        u\in C(I;H^h)\cap C^1(I;H^{h-1}), \qquad p=\partial_tu.
    \]

    Moreover, there exists $\rho_{h_0,J}\in(0,1]$ such that, if
    \[
        \sum_{j=0}^{J}\norm{\partial_t^jz(t)}_{X^{s_c}} \le\rho_{h_0,J},\qquad t\in I,
    \]
    then
    \begin{equation}\label{eq:solution-physical-bound}
        E_h(u(t),p(t)) \lesssim_{h_0,J} \sum_{j=0}^{J}\norm{\partial_t^jz(t)}_{X^{s_c}}, \qquad t\in I.
    \end{equation}
\end{proposition}

\begin{proof}
    For $t,t_*\in I$, the mild formulation gives
    \[
        z(t)=e^{(t-t_*)L}z(t_*) +\int_{t_*}^{t}e^{(t-\tau)L}g(z(\tau))\,d\tau.
    \]
    Since $L:X^{s_c}\to X^{s_c-1}$ is bounded, differentiation in $X^{s_c-1}$ gives
    \[
        \partial_tz=Lz+g(z)\quad\text{in }X^{s_c-1}.
    \]
    By \eqref{eq:canonical} and the expression for $g$,
    \[
        \partial_tu=p,\qquad \partial_tp=\Delta u-mu-f(x,u).
    \]
    These identities hold in $H_D^{h_0-1}$ and $H_D^{h_0-2}$, respectively, including when $J=0$.

    Set $Z_j=\partial_t^jz$ for $0\le j\le J$, $U_j=\partial_t^ju$ for $0\le j\le J$ and $U_{J+1}=\partial_t^Jp$. The inverse transformation in \eqref{eq:canonical} gives
    \[
        U_j=\frac{\Lambda^{-1/2}(Z_j+\overline{Z_j})}{\sqrt2}, \qquad U_{j+1}=\frac{\Lambda^{1/2}(Z_j-\overline{Z_j})}{\ii\sqrt2}, \qquad 0\le j\le J.
    \]
    In particular,
    \[
        U_j\in C(I;H_D^{h_0})\quad(0\le j\le J), \qquad U_{J+1}\in C(I;H_D^{h_0-1}).
    \]
    Thus $\gamma U_j=0$ for $0\le j\le J+1$. Differentiating \eqref{eq:kg} in time in the sense of distributions, with $\mathcal N_j=\partial_t^jf(x,u)$, yields
    \begin{equation}\label{eq:physical-elliptic-recursion}
        (-\Delta+m)U_j=-U_{j+2}-\mathcal N_j, \qquad \gamma U_j=0,\qquad 0\le j<J.
    \end{equation}

    First, for every integer $0\le a\le J$,
    \begin{equation}\label{eq:ordinary-layer}
        U_j\in C\bigl(I;H^{\min\{h_0+a,h-j\}}\bigr), \qquad 0\le j\le J+1.
    \end{equation}
    The case $a=0$ follows from the inverse formulas above. Suppose that \eqref{eq:ordinary-layer} holds for some $a<J$. The indices $j\ge J-a$ already have their final regularity. For $0\le j\le J-a-1$, the induction hypothesis gives
    \[
        U_{j+2}\in C(I;H^{h_0+a-1}),\qquad U_\ell\in C(I;H^{h_0+a})\quad(0\le\ell\le j).
    \]
    Since $h_0+a>d/2$, the Banach algebra property of $H^{h_0+a}$ and smooth composition imply $\mathcal N_j\in C(I;H^{h_0+a})$. The ordinary Dirichlet solution operator for $-\Delta+m$ is bounded from $H^{h_0+a-1}$ to $H^{h_0+a+1}\cap H_0^1$. Applying it to \eqref{eq:physical-elliptic-recursion} gives
    \[
        U_j\in C(I;H^{h_0+a+1}),\qquad 0\le j\le J-a-1.
    \]
    No boundary condition on $U_{j+2}+\mathcal N_j$ is required. This proves \eqref{eq:ordinary-layer} at the next step. Taking $a=J$ yields $u\in C(I;H^h)$ and $p\in C(I;H^{h-1})$. Since $\partial_tu=p$, the first assertion follows.

    For the quantitative estimate, fix $t\in I$ and set
    \[
        B_a=\sum_{j=0}^{J+1} \norm{U_j(t)}_{H^{\min\{h_0+a,h-j\}}}, \qquad 0\le a\le J.
    \]
    The inverse formulas give
    \[
        B_0\le C_0\sum_{j=0}^J\norm{\partial_t^jz(t)}_{X^{s_c}}
    \]
    for a constant $C_0\ge1$. For $a<J$ and $0\le j\le J-a-1$, the factorization $f(x,u)=u^3a_*(x,u)$ and the same multiplication and composition estimates give
    \[
        \norm{\mathcal N_j(t)}_{H^{h_0+a}} \lesssim_{h_0,J} B_a^3,\qquad B_a\le1.
    \]
    Indeed, each term contains at least three factors among $U_0,\ldots,U_j$, all controlled by $B_a$ in $H^{h_0+a}$. The smooth coefficient and its derivatives are bounded on the corresponding Sobolev ball. By \eqref{eq:physical-elliptic-recursion},
    \[
        \begin{aligned}
            \norm{U_j(t)}_{H^{h_0+a+1}} &\lesssim_{h_0,J} \norm{U_{j+2}(t)}_{H^{h_0+a-1}} +\norm{\mathcal N_j(t)}_{H^{h_0+a-1}}\\
            &\lesssim_{h_0,J}B_a+B_a^3.
        \end{aligned}
    \]
    The other indices contribute at most $B_a$ to $B_{a+1}$. Summing over all indices gives
    \[
        B_{a+1}\le C(B_a+B_a^3)\le 2CB_a,\qquad B_a\le1,
    \]
    where $C\ge1$ can be chosen independently of $a$ and $t$.

    Choose $\rho_{h_0,J}\in(0,1]$ so that $C_0(2C)^J\rho_{h_0,J}\le1$. Under the smallness assumption of the proposition, induction gives
    \begin{equation}\label{eq:physical-layer-bound}
        B_a\le(2C)^aB_0\le1,\qquad 0\le a\le J.
    \end{equation}
    Taking $a=J$ yields
    \[
        E_h(u(t),p(t))\le B_J \lesssim_{h_0,J}\sum_{j=0}^{J}\norm{\partial_t^jz(t)}_{X^{s_c}},
    \]
    which proves \eqref{eq:solution-physical-bound}.
\end{proof}

The same argument also gives persistence of the compatibility conditions. Indeed, \eqref{eq:ordinary-layer} with $a=J$ gives $\partial_t^\ell u\in C(I;H^{h-\ell})$ for $0\le\ell\le J+1$. For $J+2\le\ell\le h$, further differentiation of \eqref{eq:kg} in the sense of distributions gives
\[
    \partial_t^\ell u=(\Delta-m)\partial_t^{\ell-2}u -\partial_t^{\ell-2}f(x,u)\in C(I;H^{h-\ell}).
\]
Here each time derivative of $u$ in the nonlinear term belongs by induction to $C(I;H^{h-\ell+2})$, with $h-\ell+2\ge2$. For $0\le\ell\le h-1$, the trace commutes with time differentiation since all these derivatives are continuous with values in $H^1$. Hence $\gamma\partial_t^\ell u=0$ in this range and $(u(t),u_t(t))\in\mathcal M_f^h$ for every $t\in I$.

\begin{remark}\label{rem:jets-nonconic-data}
    The compatibility conditions in \eqref{eq:compat-set} are imposed on the actual initial data. Smooth pairs supported in the interior of $\mathcal M$ satisfy these conditions for every amplitude.

    Compatible data with nonzero normal derivative can also be constructed explicitly. Consider $f(x,u)=u^3$ on the Euclidean unit ball $B^d$, $d=2,3$, and let $e_1$ be a positive radial first Dirichlet eigenfunction. Set
    \[
        a=\partial_\nu e_1|_{\partial B^d}\ne0,\qquad \psi_{2j}(x)=\frac{1}{(2j)!} \left(\frac{1-|x|^2}{2}\right)^{2j},\qquad j\ge1.
    \]
    Since $(1-|x|^2)/2$ vanishes on the boundary and has outer normal derivative $-1$ there,
    \[
        \gamma\Delta^\ell\psi_{2j}=0\quad(0\le\ell<j), \qquad \gamma\Delta^j\psi_{2j}=1.
    \]

    For $p_0=0$, all odd jets vanish by \eqref{eq:compat-recursion}. For $S=7$, the conditions on $U_0,U_2,U_4$ reduce successively to $\gamma u_0=\gamma\Delta u_0=\gamma\Delta^2u_0=0$. Under these conditions, the remaining equation $\gamma U_6=0$ reduces to
    \[
        \gamma\Delta^3u_0=\gamma\Delta^2(u_0^3) =-24(d-1)(\partial_\nu u_0)^3.
    \]
    Indeed, $\mathcal N_2=3u_0^2U_2$ has vanishing Laplacian on the boundary, and the last equality follows from \eqref{eq:curvature}. Thus the data
    \[
        u_0^\delta=\delta e_1-24(d-1)\delta^3a^3\psi_6, \qquad p_0^\delta=0,
    \]
    belong to $\mathcal M_f^7$. For $\delta\ne0$, scaling this pair by a factor in $(0,1)$ violates the condition on $U_6$, since the two sides scale linearly and cubically, respectively.

    More generally, for any fixed integer $S\ge7$, set
    \[
        u_0^\delta=\delta e_1+ \sum_{j=3}^{\lfloor(S-1)/2\rfloor}c_j(\delta)\psi_{2j}, \qquad p_0^\delta=0.
    \]
    By induction in \eqref{eq:compat-recursion}, $U_{2j}$ is the sum of $\Delta^ju_0^\delta$ and terms involving spatial derivatives of $u_0^\delta$ of order at most $2j-2$. All spatial derivatives of $\psi_{2j}$ of order less than $2j$ vanish on the boundary. Hence the coefficient of $c_j(\delta)$ in $\gamma U_{2j}$ is one, and the terms with higher indices have no effect on this trace. Radial symmetry makes each trace constant on $\partial B^d$. Thus $\gamma U_{2j}=0$ determines $c_j(\delta)$ uniquely once the preceding coefficients have been chosen.

    The linear part of $U_{2j}$ is $(\Delta-m)^ju_0^\delta$, whose contribution from $\delta e_1$ has zero trace. All nonlinear terms have degree at least three in the data. Finite induction therefore gives $c_j(\delta)=O_S(\delta^3)$ as $\delta\to0$. Consequently,
    \[
        (u_0^\delta,p_0^\delta)\in\mathcal M_f^S,\qquad E_S(u_0^\delta,p_0^\delta)\lesssim_S|\delta|, \qquad \partial_\nu u_0^\delta|_{\partial B^d}=\delta a.
    \]
\end{remark}

\subsection{Completion of the proof}\label{subsec:kg-proof}

\begin{proof}[Proof of Theorem~\ref{thm:main}]
    Let $\mathfrak M$ be the set of full measure given by Proposition~\ref{prop:mass}. For every $m\in\mathfrak M$, Assumption~\ref{ass:spectral} holds with $\beta=d$. Taking $h_0=4$ in Lemma~\ref{lem:geometric-spaces} verifies Assumption~\ref{ass:nonlinear} with $b=\nu=3/2$ and $s_c=7/2$.

    Fix $m\in\mathfrak M$. For any integer $h\ge4$ and any $R\ge1$, set $J=h-4$ and choose $K=K(J,R+1)$ as in Theorem~\ref{thm:abstract}. Then $S=h+2K=h_0+J+2K$. Given $B>0$, suppose that $(u_0,p_0)$ satisfies \eqref{eq:geometric-data}.

    Since $\mathcal M_f^S\subset\mathcal M_f^h$, Proposition~\ref{prop:physical-small-jets} with $N=J$ gives
    \[
        \max_{0\le j\le J}\norm{Z_j}_{X^{s_c}}\lesssim_h\varepsilon.
    \]
    In particular, $z_0=Z_0\in U_c$ for sufficiently small $\varepsilon$.

    Applying Remark~\ref{rem:physical-bounded-jets} with $N=J+2K$ yields
    \[
        z_0\in\mathcal D_g^{J+2K}(X^{s_c}),\qquad z_0^{(j)}=Z_j,\quad 0\le j\le J+2K.
    \]
    Consequently,
    \[
        \mathfrak J_J(z_0)\le C_h\varepsilon, \qquad \mathfrak J_{J+2K}(z_0)\le C_{S,B}.
    \]
    We apply Theorem~\ref{thm:abstract} with $C_h\varepsilon$, $C_{S,B}$ and $R+1$ in place of $\varepsilon$, $B$ and $R$, respectively. Since
    \[
        (C_h\varepsilon)^{-(R+1)}\ge\varepsilon^{-R}
    \]
    for sufficiently small $\varepsilon$, we obtain a unique solution
    \[
        z\in C^{J+2K}(I;X^{s_c}),\qquad I=[-\varepsilon^{-R},\varepsilon^{-R}],
    \]
    satisfying
    \[
        \sum_{j=0}^J\norm{\partial_t^jz(t)}_{X^{s_c}}\lesssim_{h,R}\varepsilon,\qquad t\in I.
    \]

    By the first assertion of Proposition~\ref{prop:quantitative-physical-jets} with $J$ replaced by $J+2K$, the inverse transformation \eqref{eq:canonical} gives a solution $u=\mathcal U(z)$ of \eqref{eq:kg} with $u(0)=u_0$, $u_t(0)=p_0$ and
    \[
        u\in C(I;H^S)\cap C^1(I;H^{S-1}).
    \]
    This step uses only the continuity of the time derivatives through order $J+2K$ in $X^{s_c}$.

    For $\varepsilon_0$ sufficiently small, the sum of the norms of the time derivatives through order $J=h-4$ is at most $\rho_{4,J}$ on $I$. Applying \eqref{eq:solution-physical-bound} at this order gives
    \[
        E_h(u(t),u_t(t)) \lesssim_h\sum_{j=0}^J \norm{\partial_t^jz(t)}_{X^{s_c}} \lesssim_{h,R}\varepsilon,\qquad t\in I,
    \]
    which proves \eqref{eq:target-bound}.

    Finally, any solution in the stated class satisfies $\gamma u=\gamma\Delta u=0$ by \eqref{eq:kg} and $f(x,0)=0$. Differentiating in time gives the same traces for $u_t$. Thus \eqref{eq:spectral-domain} and \eqref{eq:canonical} give $z\in C(I;X^{7/2})$, and uniqueness follows from local uniqueness for \eqref{eq:abstract-evolution}.
\end{proof}

\medskip
\noindent\textbf{Declaration on the use of AI.} In preparing this manuscript, the authors used \mbox{ChatGPT} (\mbox{GPT-6 Pro} and \mbox{GPT-6.3 Astra}) to test ideas, carry out technical calculations, explore simpler arguments, and refine the exposition. In particular, these tools were used to assist with arguments involving Fourier transforms, Schwartz functions, and distributional derivatives. The authors independently reviewed and verified all material prepared with the aid of these tools and accept full responsibility for the accuracy, integrity, and originality of the manuscript.

\end{document}